\documentclass[11pt]{amsart}
\usepackage[hmargin=1.08in,vmargin=1in]{geometry}
\usepackage[T1]{fontenc}
\usepackage{lmodern}
\usepackage[expansion=false]{microtype}
\usepackage{amssymb}
\usepackage{tikz}
\usepackage[hidelinks]{hyperref}

\newtheorem{theorem}{Theorem}
\newtheorem{lemma}{Lemma}[section]
\newtheorem{corollary}[lemma]{Corollary}
\newtheorem{proposition}[lemma]{Proposition}
\theoremstyle{definition}
\newtheorem{definition}[lemma]{Definition}
\newtheorem{example}{Example}
\newcommand{\R}{\mathbb R}
\newcommand{\I}{\mathrm I}
\newcommand{\II}{\mathrm{II}}
\newcommand{\III}{\mathrm{III}}
\newcommand{\op}{\mathrm{op}}
\newcommand{\dd}{\,\mathrm d}

\title[Exponential growth of peak curvature on hyperbolic disks]
{Exponential growth of peak curvature for $C^2$ isometric immersions of hyperbolic disks}
\hypersetup{pdftitle={Exponential growth of peak curvature for C\texttwosuperior\ isometric immersions of hyperbolic disks}}
\author[S. C. Venkataramani]{Shankar C.\ Venkataramani}
\address{Department of Mathematics, University of Arizona\newline
617 N.\ Santa Rita Ave., Tucson, AZ 85721\textnormal{-}0089, USA}
\email{shankar@arizona.edu}
\hypersetup{pdfauthor={Shankar C. Venkataramani}}
\thanks{This material is based upon work supported by the National
Science Foundation under Award No.~DMS-2511503.}

\begin{document}
\raggedbottom
\begin{abstract}
For every $R>0$ and every $C^2$ isometric immersion $Y:D(R)\to\mathbb{R}^3$ of an open
radius-$R$ disk in $\mathbb{H}^2$, the supremum $M(Y)$ of the absolute principal
curvatures satisfies $M(Y)\ge C^{-1}e^{\alpha R}$ for absolute constants $C>1$ and
$\alpha>0$. Let $M_*(R)$ be the infimum of $M(Y)$ over such immersions. An explicit
example using Minding's bobbin gives $M_*(R)\le\cosh R$. Thus, for large $R$, $\log
M_*(R)$ grows linearly in $R$ up to positive constant factors.

The lower bound follows from an estimate for the angle $\omega$ between asymptotic
directions, which satisfies the integrated sine--Gordon equation. Averaging over
rectangles gives a sequence of nested rectangles in which the sine integral at least
doubles at each outward step. On a large characteristic square, the number of steps is
proportional to its side length, and the innermost rectangle has side lengths comparable
to those of the square. Since the sine integral over any characteristic rectangle is
bounded by $2\pi$, $\sin\omega$ must be exponentially small somewhere. The disk admits
characteristic squares of side arbitrarily close to $R$, and $\sin\omega\ge1/M(Y)$ gives
the exponential curvature bound.

For smooth isometric immersions of normal disks $D(R)$ with variable curvature $K=-k^2$,
$k\ge\kappa>0$, the integrated angle equation has additional boundary terms involving
first derivatives of $\log k$. Averaging over endpoints again gives $M(Y)\ge
C_1^{-1}\kappa\exp(c\kappa\min\{R,L(R)^{-1}\})$ for absolute $c,C_1>0$, where
$L(R)=\sup_{D(R)}|\nabla\log k|<\infty$. Taking the supremum of this bound over normal
subdisks also gives estimates when $k$ has no positive lower bound or $|\nabla\log k|$
is unbounded on $D(R)$.
\end{abstract}
\maketitle

\section{Introduction}

Hilbert's theorem rules out a complete regular isometric immersion of
the hyperbolic plane in Euclidean three-space \cite{Hilbert1901}.
Efimov extended the obstruction to complete \(C^2\) surfaces whose
Gaussian curvature is bounded above by a negative constant
\cite{Efimov1964}. A finite disk poses a different question. Smooth
isometric immersions exist for every finite intrinsic radius, as Example~\ref{ex:bobbin} shows, and there
is no largest radius to ask for. Instead, we can ask the quantitative question -- how small can the largest
absolute principal curvature be as the disk grows?

Let \(D(R)\subset\mathbb H^2\) be the open geodesic disk of radius \(R\)
with curvature \(K=-1\). For a \(C^2\) isometric immersion
\(Y:D(R)\to\R^3\), we define
\[
    M(Y)=\sup_{p\in D(R)}\|S_Y(p)\|_{\op},
\]
where \(S_Y\) is the shape operator, with the operator norm taken in the
induced metric.
\begin{example}[Minding's bobbin]\label{ex:bobbin}
As in \cite[Example~3.4 and Eq.~(3.11)]{SV2021}, take a surface of revolution with
radius \(\rho(s)=b^{-1}\cosh s\). If \(s\) is arclength along a meridian
from the waist, the height satisfies
\(z'=\sqrt{1-\rho'^2}\). At the lip, where \(|s|=\operatorname{arsinh} b\),
we have \(|\rho'|=1\) and \(z'=0\), so the meridional curvature
\[
 q(s)=\frac{\rho''(s)}{z'(s)}
     =\frac{\cosh s}{\sqrt{b^2-\sinh^2s}}
\]
diverges. Unwrapping the angle as \(b\tau\) gives the hyperbolic metric
\(\mathrm ds^2+\cosh^2s\,\mathrm d\tau^2\). The centered disk lies in
\(|s|<R\), so \(b>\sinh R\) keeps it short of the lip.

The meridional curvature increases from \(1/b\) at the waist to \(q(R)\)
at the disk boundary along a meridian. The azimuthal magnitude is
\(1/q(s)\), so its maximum is \(b\) at the waist. Increasing \(b\)
moves the lip farther out and lowers \(q(R)\), but increases the
azimuthal curvature at the waist. The two costs balance at \(b=q(R)=\cosh R\), giving
\(M(Y)=\cosh R\).
\end{example}

The matching {\em lower bound} for pseudospherical surfaces $(K=-1)$ is exponential in $R$.

\begin{theorem}[Disk estimate]\label{thm:disk}
There are absolute constants \(C>1\) and \(\alpha>0\) such that for
each \(R>0\), every \(C^2\) isometric immersion \(Y:D(R)\to\R^3\)
of the open disk of radius \(R\) in the hyperbolic plane of curvature
\(-1\) satisfies
\[
    M(Y)\ge C^{-1}e^{\alpha R}.
\]
\end{theorem}

Let \(M_*(R)\) be the infimum of \(M(Y)\) over these immersions.
Example~\ref{ex:bobbin} and Theorem~\ref{thm:disk} give
\begin{equation}\label{eq:optimal-order}
    C^{-1}e^{\alpha R}\le M_*(R)\le \cosh R .
\end{equation}
Thus \(\log M_*(R)\) is comparable to \(R\) for large \(R\).

\subsection{Earlier work and the growth rate}

Why expect exponential growth when \(K=-1\)? In unit-speed
asymptotic coordinates the angle \(\omega\) satisfies the
sine--Gordon equation \(\omega_{uv}=\sin\omega\). Holmgren used
its integrated form to show that a characteristic strip with
suitable initial angle data cannot extend indefinitely
\cite{Holmgren1902}. More directly related to the growth rate,
numerical minimization of peak curvature on a characteristic
square gave angle profiles close to functions of \(u+v\) alone
\cite[\S5.1]{GemmerV2011}. This suggested looking at surfaces
of revolution, for which the sine-Gordon equation reduces to an ODE, the pendulum
equation, and exponential growth can be proved
\cite{GemmerV2011}. It was conjectured in
\cite[\S5, Eq.~(5.1)]{SV2021} that, over all \(C^2\) isometric
immersions of the disk, including immersions without axial symmetry, \(\log M_*(R)\) is of order \(R\).
The bounds in \eqref{eq:optimal-order} establish this order.

For variable negative curvature, Efimov showed that a geodesic
disk of radius \(R\) on a \(C^3\) surface with \(K\le-1\) and
absolute normal curvatures bounded by \(M\) satisfies
\(R\le\pi\sqrt{1+M^2}\)
\cite[pp.~101--102]{Efimov1955}; see also
\cite[p.~871]{PoznyakShikin1976}. This gives a linear lower
bound on peak curvature at large radius without requiring control of
derivatives of \(K\).

For smooth isometric immersions of normal disks with \(K=-k^2\)
and \(k\ge\kappa>0\), Theorem~\ref{prop:vc-exp} in this paper gives, with
absolute constants \(c,C>0\),
\[
 \log\!\left(\frac{C M(Y)}{\kappa}\right)
 \ge c\kappa\min\{R,L(R)^{-1}\},
\]
where \(L(R)=\sup_{D(R)}|\nabla\log k|<\infty\) is the inverse of the
curvature-variation length.
For fixed \(\kappa\), the lower bound on \(\log M(Y)\) grows linearly
with \(R\) while \(RL(R)\le1\). Beyond this point the length entering
the estimate is \(L(R)^{-1}\).
Example~\ref{ex:offset-bobbin} realizes this crossover in order of
magnitude for a single fixed metric with slowly varying curvature:
the logarithm of the optimal
peak curvature grows on the scale of \(R\) up to
\(R\asymp\varepsilon^{-1}\), then levels off on the scale of
\(\varepsilon^{-1}\).

\subsection{Proof strategy}\label{sec:proof-strategy}

A bound on the shape operator keeps the two asymptotic directions
away from coincidence: it gives a lower bound on their angle and on
its supplement. To use that bound, we pass from the intrinsic disk to
a centered disk for the auxiliary flat metric \((\I+\III)/2\)
\cite[App.~1, pp.~529--530]{TKM}. The local Euclidean coordinates of
this metric fit together to give a map to the plane, the {\em developing
map}. We only need this map to be one-to-one on the centered flat
disk, where we use it to fit a characteristic square with side as
close to \(R\) as desired.

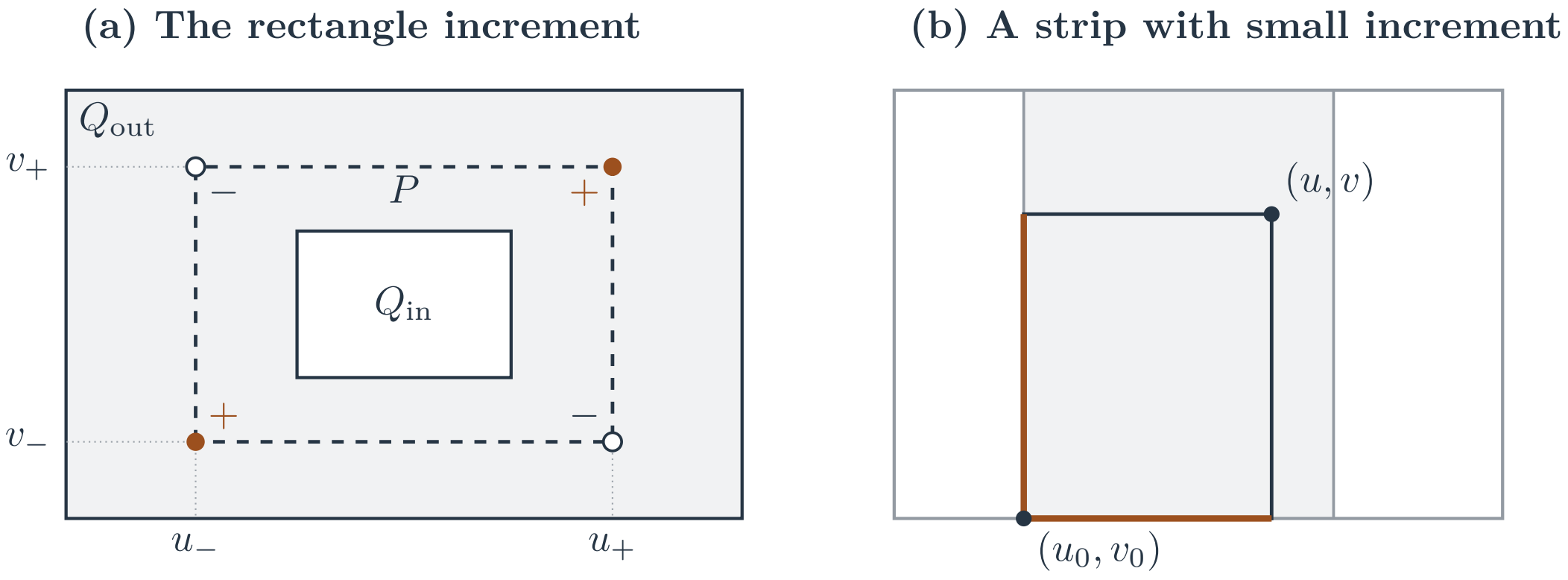
\begin{figure}[htbp]
\centering
\begingroup
\definecolor{ink}{HTML}{263544}
\definecolor{accent}{HTML}{9C501E}
\definecolor{shell}{HTML}{F1F2F3}
\begin{tikzpicture}[x=1cm,y=1cm,font=\small,text=ink]
  \begin{scope}
    \node[anchor=west,font=\small\bfseries] at (0,4.35) {(a) The rectangle increment};
    \fill[shell] (0,0) rectangle (6,3.8);
    \draw[ink,line width=.8pt] (0,0) rectangle (6,3.8);
    \fill[white] (2.05,1.25) rectangle (3.95,2.55);
    \draw[ink,line width=.8pt] (2.05,1.25) rectangle (3.95,2.55);
    \draw[ink,dashed,line width=.9pt] (1.15,.68) rectangle (4.85,3.12);
    \node[anchor=north west,inner sep=3pt] at (0,3.8) {$Q_{\mathrm{out}}$};
    \node[anchor=north,inner sep=2pt] at (3,3.12) {$P$};
    \node at (3,1.9) {$Q_{\mathrm{in}}$};

    \draw[ink!45,densely dotted] (1.15,.68)--(1.15,0)
      (4.85,.68)--(4.85,0) (1.15,.68)--(0,.68)
      (1.15,3.12)--(0,3.12);
    \node[anchor=north] at (1.15,0) {$u_-$};
    \node[anchor=north] at (4.85,0) {$u_+$};
    \node[anchor=east] at (0,.68) {$v_-$};
    \node[anchor=east] at (0,3.12) {$v_+$};

    \fill[accent] (1.15,.68) circle (2.3pt);
    \fill[accent] (4.85,3.12) circle (2.3pt);
    \draw[ink,fill=white,line width=.7pt] (1.15,3.12) circle (2.3pt);
    \draw[ink,fill=white,line width=.7pt] (4.85,.68) circle (2.3pt);
    \node[accent,anchor=south west,inner sep=3pt] at (1.15,.68) {$+$};
    \node[accent,anchor=north east,inner sep=3pt] at (4.85,3.12) {$+$};
    \node[anchor=north west,inner sep=3pt] at (1.15,3.12) {$-$};
    \node[anchor=south east,inner sep=3pt] at (4.85,.68) {$-$};
  \end{scope}
  \begin{scope}[shift={(7.35,0)}]
    \node[anchor=west,font=\small\bfseries] at (0,4.35) {(b) A strip with small increment};
    \fill[shell] (1.15,0) rectangle (3.9,3.8);
    \draw[ink!50,line width=.8pt] (0,0) rectangle (5.4,3.8);
    \draw[ink!50,line width=.7pt] (1.15,0)--(1.15,3.8) (3.9,0)--(3.9,3.8);
    \draw[ink,line width=.9pt] (1.15,0) rectangle (3.35,2.7);
    \draw[accent,line width=1.6pt] (1.15,2.7)--(1.15,0)--(3.35,0);
    \fill[ink] (1.15,0) circle (2pt) (3.35,2.7) circle (2pt);
    \node[anchor=north west,inner sep=3pt] at (1.15,0) {$(u_0,v_0)$};
    \node[anchor=south west,inner sep=3pt] at (3.35,2.7) {$(u,v)$};
  \end{scope}
\end{tikzpicture}
\endgroup
\caption{(a) The four signs in the increment of \(P\). The rectangle identity~\eqref{eq:H}
bounds the sine integral over \(Q_{\mathrm{in}}\) by the sum of the angles
at the two positive corners of \(P\). (b) On a strip with small increment,
the increment of the corner rectangle measures the error in recovering
the angle at \((u,v)\) from the bottom and left edge values of the strip.}
\label{fig:strip}
\end{figure}

The Hazzidakis identity (Lemma~\ref{lem:hazzidakis}) equates the
integral of \(\sin\omega\) over a characteristic rectangle with its
{\em increment}, the alternating sum of its four corner angles (Figure~\ref{fig:strip}(a)).
For \(P=[u_-,u_+]\times[v_-,v_+]\), this is
\begin{equation}\label{eq:H}
\begin{aligned}
 \int_P\sin\omega\dd u\dd v&=\Delta_P\omega\\
 &:=\omega(u_-,v_-)+\omega(u_+,v_+)
 -\omega(u_-,v_+)-\omega(u_+,v_-).
\end{aligned}
\end{equation}
We use the same notation \(\Delta_Pg\) for the increment of any
function \(g\). For continuous \(\omega\), identity \eqref{eq:H} on every
such rectangle is equivalent to the sine--Gordon equation in the sense
of distributions.
For finite \(M=M(Y)\), Lemma~\ref{lem:shape} gives \(M\ge1\) and
\(\sin\omega\ge2/(M+M^{-1})\). On a characteristic square \(P\) of
side \(0<\ell<R\), Lemma~\ref{lem:disk-square} and \eqref{eq:H} give
\[
 \frac{2\ell^2}{M+M^{-1}}\le\int_P\sin\omega\dd u\dd v
 =\Delta_P\omega\le2\pi.
\]
Letting \(\ell\uparrow R\) gives the quadratic bound
\begin{equation}\label{eq:quadratic}
 M+M^{-1}\ge\frac{R^2}{\pi},
\end{equation}
and hence \(M\ge R^2/(2\pi)\).

To obtain the exponential bound in Theorem~\ref{thm:disk}, we use the rectangle identity~\eqref{eq:H} to
compare the sine integrals over nested rectangles. Suppose
\(Q_{\mathrm{in}}\subset P\subset Q_{\mathrm{out}}\).
Then
\[
 \int_{Q_{\mathrm{in}}}\sin\omega\dd u\dd v
 \le\Delta_P\omega\le\omega(u_-,v_-)+\omega(u_+,v_+).
\]
We can vary the four endpoints of \(P\) independently while keeping the
inner and outer rectangles fixed. Averaging over these choices turns the
corner values into area averages over subsets of the region between
the two rectangles. To control these averages by the sine integral
over this region, we need to choose the endpoints so that the angle at
the corners is bounded by a fixed multiple of its sine.

To make these independent choices of endpoints, we seek a product
\(S_1\times S_2\), with each \(S_i\) occupying a fixed fraction of its
axis, on which the angle has oscillation at most \(\pi/2\). If we divide
the square into a fixed number of equal-width strips, the pigeonhole
principle gives one with a small increment (Figure~\ref{fig:strip}(b)).
On the strip the angle is the sum of its bottom and left edge traces,
up to a constant and a small error. Restricting each trace to a short
range while retaining a fixed fraction of its domain gives the desired
product.

On this product set either \(\omega\le3\pi/4\) throughout or
\(\omega\ge\pi/4\) throughout since the total oscillation is bounded by $\pi/2$. In the first case take \(g=\omega\).
In the second case, with the square centered at the origin, take
\(g(u,v)=\pi-\omega(u,-v)\) and replace \(S_2\) by its reflection,
retaining the notation \(S_2\). This preserves the rectangle identity
\eqref{eq:H}. In either case \(g\le3\pi/4\) on \(S_1\times S_2\), and
hence \(\sin g\ge cg\) there for a fixed \(c>0\).

Choose the nested rectangles so that the portion of \(S_i\) between
each pair of corresponding sides has a fixed positive length.
Averaging over rectangles with endpoints chosen independently from
these portions (Figure~\ref{fig:endpoint-averaging}), and using the bound
\(\sin g\ge cg\) on the product, gives
\[
 \int_{Q_{\mathrm{in}}}\sin g\dd u\dd v
 \le C
 \int_{Q_{\mathrm{out}}\setminus Q_{\mathrm{in}}}\sin g\dd u\dd v
\]
for a fixed \(C>0\).

We repeat this construction, moving the sides outward so that the same
length of each \(S_i\) is traversed at every step. The sine integral
increases by a factor of at least \(1+C^{-1}\) at each step. Since the
sets \(S_i\) occupy fixed fractions of their axes, on a large
characteristic square the number of steps is proportional to the side
length, while the innermost rectangle still occupies a fixed fraction
of the square. The bounded total sine integral then forces the angle to
be exponentially close to \(0\) or \(\pi\) somewhere.

When the Gaussian curvature varies, the rectangle identity~\eqref{eq:vc-signed-rectangle} relates
the integral of \(k^2\) with respect to area to the corner angles and
additional signed boundary integrals. Averaging over the positions of
the edges bounds the boundary contributions by integrals over strips
between the inner and outer rectangles
(Figure~\ref{fig:endpoint-averaging}). Pointwise bounds on the boundary
integrands allow these strip integrals to be controlled by the integral
of \(k^2\) over the region between the rectangles. The same iteration
then applies, on a scale limited by both the disk radius and the
curvature-variation length.

Section~\ref{sec:square} establishes the exponential estimate for
characteristic rectangles. Section~\ref{sec:geometry} transfers this
estimate to the intrinsic disk. Section~\ref{sec:variable} extends the
argument to disks of variable negative curvature.
Section~\ref{sec:discussion} compares the disk bounds with global
nonexistence results and bounds for branched immersions. The appendix
collects the geometric inputs used in the proofs.

\section{The characteristic rectangle estimate}\label{sec:square}

\begin{proposition}[Square estimate]\label{thm:square}
There are absolute constants $C>1$ and $\alpha>0$ such that for all $s>0$, all $0<\varepsilon\le\pi/2$, and all continuous $\omega:[0,s]^2\to[\varepsilon,\pi-\varepsilon]$ satisfying \eqref{eq:H} on every closed axis-parallel subrectangle,
\[
    \varepsilon\le C e^{-\alpha s}.
\]
\end{proposition}

\begin{proposition}[One-sided rectangle estimate]\label{thm:one-sided}
Let $\omega:[0,s_1]\times[0,s_2]\to[\varepsilon,\pi-\varepsilon]$ be continuous, where $s_1,s_2>0$ and $0<\varepsilon\le\pi/2$. Suppose that for some $w_0>0$ and all closed axis-parallel subrectangles $P$,
\begin{equation}\label{eq:one-sided-law}
 \Delta_P\omega\ge w_0\int_P\sin\omega\,du\,dv.
\end{equation}
Then $\varepsilon\le C\exp(-\alpha\sqrt{w_0s_1s_2})$ for absolute constants $C>1$ and $\alpha>0$.
\end{proposition}

Proposition~\ref{thm:square} is the case \(s_1=s_2\) and \(w_0=1\) of Proposition~\ref{thm:one-sided}. The proof below uses the lower law \eqref{eq:one-sided-law} throughout.

\subsection{Selecting a product set}

To compare the angle with its sine, we use the chord bound
\(\sin t\ge c_\theta t\) for \(0\le t\le\theta=3\pi/4\), where
\(c_\theta=\sin\theta/\theta\). We seek a product set \(S_1\times S_2\) on which
either the angle \(\omega\) or its supplement \(\pi-\omega\) is everywhere at most
\(\theta\). Each of the factors $S_1$ and $S_2$
should occupy a fixed fraction of its coordinate interval.

\begin{lemma}[A product with a common upper angle bound]\label{lem:product}
Let \(Q=[a_1,b_1]\times[a_2,b_2]\) be a rectangle with side lengths
\(s_i=b_i-a_i>0\), and let \(\omega:Q\to[0,\pi]\) be continuous.
Suppose that for some \(0 \le \eta < \tfrac{1}{12}\pi\),
\[
 \Delta_P\omega\ge-\eta
\]
for every closed subrectangle \(P\subset Q\). Let \(N\) be a positive
integer such that
\[
 \frac{2\pi}{N}+3\eta\le\frac{\pi}{4}.
\]
Then there exist compact sets \(S_i\subset[a_i,b_i]\) and an angle \(g\)
satisfying
\begin{equation}\label{eq:product}
 |S_1|\ge\frac{s_1}{8N},\qquad |S_2|\ge\frac{s_2}{8},\qquad
 g\le\theta=\frac{3\pi}{4}\quad\text{on }S_1\times S_2.
\end{equation}
Here \(g\) is either \(\omega\) or \(\pi-\omega\circ T\), where \(T\)
is the reflection \(T(u,v)=(u,a_2+b_2-v)\). In the latter case,
\(\Delta_Pg=\Delta_{T(P)}\omega\).
\end{lemma}

\begin{proof}
The increment of the whole rectangle is at most \(2\pi\). Divide it
into \(N\) vertical strips of equal width. By additivity, one strip has
increment at most \(2\pi/N\).
On this strip \(I\times[a_2,b_2]\), write the angle in terms of
its two edge traces,
\[
 \omega(u,v)=\omega(u,v_0)+\omega(u_0,v)-\omega(u_0,v_0)
             +\mathcal R(u,v),
\]
where \((u_0,v_0)\) is the lower-left corner and \(\mathcal R(u,v)\) is
the increment on \([u_0,u]\times[v_0,v]\) (Figure~\ref{fig:strip}(b)).
The rest of the strip can be partitioned into two rectangles, each
with increment at least \(-\eta\). Consequently,
\[
 -\eta\le\mathcal R(u,v)\le\frac{2\pi}{N}+2\eta.
\]

Each edge trace takes values in \([0,\pi]\). Divide this interval into
eight closed intervals of length \(\pi/8\).
For each trace, one interval has a preimage of measure at least
one eighth of the length of its domain. Take these two preimages
as \(S_1,S_2\).
They are compact and satisfy
\[
 |S_1|\ge \frac{|I|}{8}=\frac{s_1}{8N},\qquad |S_2|\ge\frac{s_2}{8}.
\]
The oscillation of \(\omega\) on their product is at most
\[
 \frac{\pi}{8}+\frac{\pi}{8}+\frac{2\pi}{N}+3\eta\le\frac{\pi}{2}.
\]

If \(\sup_{S_1\times S_2}\omega\le\theta\), take \(g=\omega\).
Otherwise \(\inf_{S_1\times S_2}\omega>\pi/4\), so take
\(g=\pi-\omega\circ T\) and replace \(S_2\) by its reflection. Reflection
and supplementation each reverse the corner increment, so their
composition gives \(\Delta_Pg=\Delta_{T(P)}\omega\).
\end{proof}

\subsection{Averaging over rectangle endpoints}
How much does the integral of \(\sin g\) increase as we enlarge a
rectangle? To also treat variable curvature (Section~\ref{sec:variable}),
we consider equations of the form
\[
 g_{uv}=\rho+H_u+J_v,\qquad \rho\ge0,
\]
in the sense of distributions. For continuous \(g,\rho,H,J\) on a
rectangle \(Q\), integrating over a subrectangle \(P\subset Q\) gives
\[
 \Delta_Pg=\int_P\rho\dd u\dd v+\mathcal F(P),
\]
where \(\mathcal F(P)\) is the {\em flux} of the vector field \((H,J)\)
across \(\partial P\). For \(P=[u_-,u_+]\times[v_-,v_+]\),
\begin{equation}\label{eq:vc-flux}
\begin{split}
 \mathcal F(P)
 &=\int_{v_-}^{v_+}\bigl[H(u_+,v)-H(u_-,v)\bigr]\dd v\\
 &\quad+\int_{u_-}^{u_+}\bigl[J(u,v_+)-J(u,v_-)\bigr]\dd u.
\end{split}
\end{equation}
We call \(\int_P\rho\dd u\dd v\) the mass of \(P\).

\begin{lemma}[Endpoint averaging]\label{lem:endpoint-averaging}
Let \(Q\) be a closed nondegenerate axis-parallel rectangle,
and let \(g,\rho,H,J\) be continuous on \(Q\), with \(g,\rho\ge0\).
Suppose that every closed subrectangle \(P\subset Q\) satisfies
\begin{equation}\label{eq:endpoint-law}
 \Delta_Pg\ge\int_P\rho\dd u\dd v+\mathcal F(P).
\end{equation}
Let \(S_i\) be compact subsets of the respective coordinate intervals
of \(Q\). Assume that for constants \(A_0>0\), \(B_0\ge0\),
\begin{equation}\label{eq:endpoint-bounds}
 g\le A_0\rho\quad\hbox{on }S_1\times S_2,
 \qquad |H|,|J|\le B_0\rho\quad\hbox{on }Q.
\end{equation}
Consider rectangles \(Q_{\mathrm{in}}\subset Q_{\mathrm{out}}\subset Q\), where
\[
 Q_{\mathrm{in}}=[a_1,b_1]\times[a_2,b_2],\qquad
 Q_{\mathrm{out}}=[A_1,B_1]\times[A_2,B_2].
\]
Define the sets of admissible endpoints
between the two rectangles by
\[
 E_i^-=S_i\cap[A_i,a_i],\qquad E_i^+=S_i\cap[b_i,B_i].
\]
Suppose \(|E_i^-|=|E_i^+|=\delta_i>0\). Then
\begin{equation}\label{eq:endpoint-shell}
 \int_{Q_{\mathrm{in}}}\rho\dd u\dd v
 \le
 \left[\frac{A_0}{\delta_1\delta_2}
       +\frac{B_0}{\delta_1}+\frac{B_0}{\delta_2}\right]
 \int_{Q_{\mathrm{out}}\setminus Q_{\mathrm{in}}}\rho\dd u\dd v.
\end{equation}
\end{lemma}

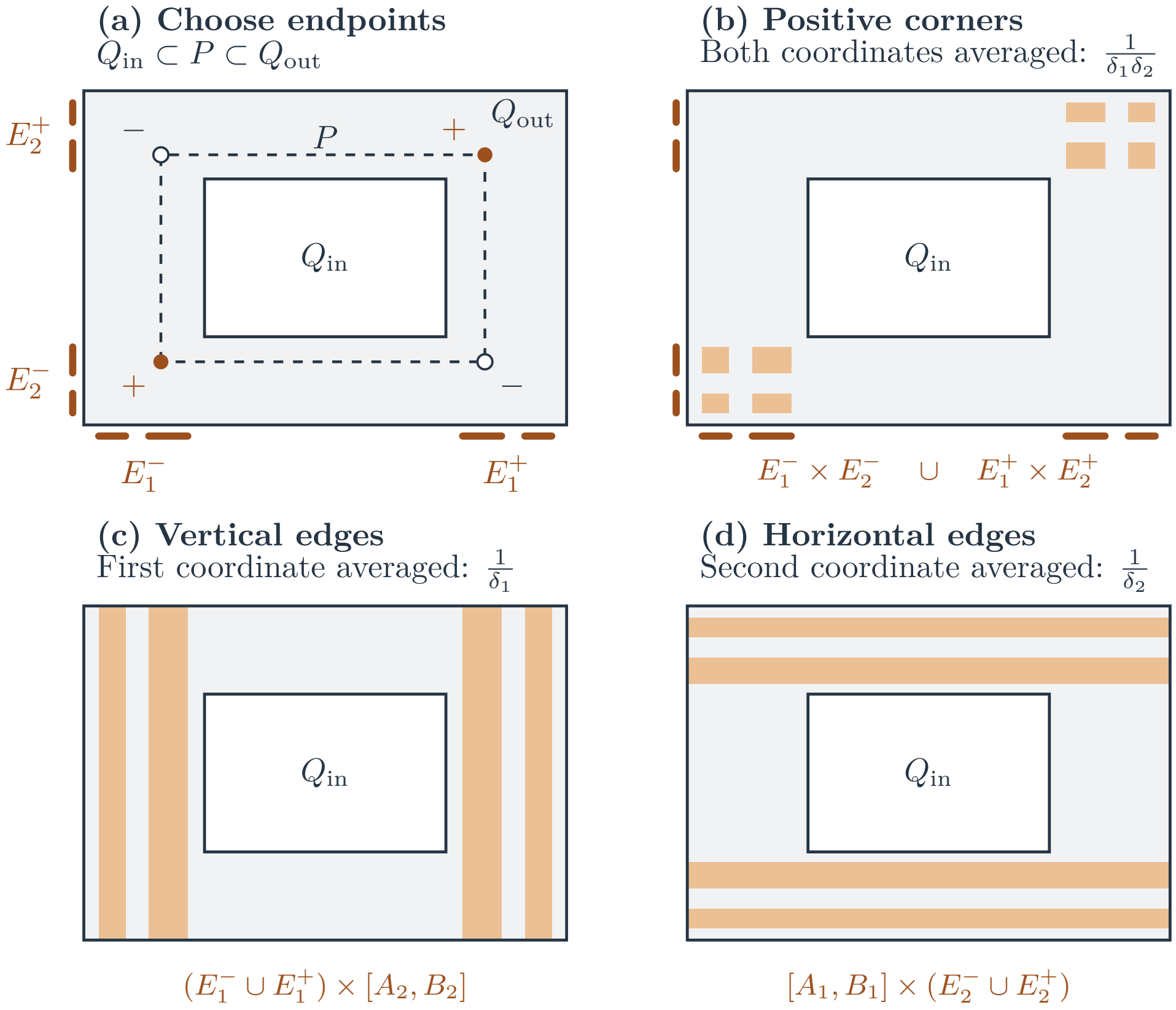
\begin{figure}[htbp]
\centering
\begingroup
\definecolor{ink}{HTML}{263544}
\definecolor{accent}{HTML}{9C501E}
\definecolor{support}{HTML}{EBC094}
\definecolor{shell}{HTML}{F1F2F3}
\begin{tikzpicture}[x=1.0cm,y=1.0cm,font=\small, text=ink,
  inner/.style={draw=ink,line width=.9pt}, outer/.style={draw=ink,line width=.9pt},
  selected/.style={accent,line width=2.2pt,line cap=round},
  sample/.style={draw=ink,dashed,line width=.85pt}]
\def\EAleftparts{.16/.45,.70/1.12}
\def\EArightparts{4.08/4.50,4.75/5.04}
\def\EAbottomparts{.13/.34,.56/.84}
\def\EAtopparts{2.76/3.04,3.26/3.47}
\newcommand{\EAbase}{%
  \fill[shell] (0,0) rectangle (5.2,3.6);
  \fill[white] (1.3,.95) rectangle (3.9,2.65);}
\newcommand{\EAborders}{%
  \draw[outer] (0,0) rectangle (5.2,3.6);
  \draw[inner] (1.3,.95) rectangle (3.9,2.65);}
\newcommand{\EAsets}{%
  \foreach \l/\r in \EAleftparts {\draw[selected] (\l,-.12)--(\r,-.12);}
  \foreach \l/\r in \EArightparts {\draw[selected] (\l,-.12)--(\r,-.12);}
  \foreach \l/\r in \EAbottomparts {\draw[selected] (-.12,\l)--(-.12,\r);}
  \foreach \l/\r in \EAtopparts {\draw[selected] (-.12,\l)--(-.12,\r);}}
\newcommand{\EAheading}[2]{%
  \node[anchor=west,font=\small\bfseries] at (0,4.34) {#1};
  \node[anchor=west,font=\small] at (0,3.98) {#2};}
\begin{scope}
  \EAheading{(a) Choose endpoints}{\(Q_{\mathrm{in}}\subset P\subset Q_{\mathrm{out}}\)}
  \EAbase
  \EAborders
  \EAsets
  \draw[sample] (.83,.68) rectangle (4.32,2.91);
  \node[fill=white,inner sep=1.5pt] at (2.6,1.8) {\(Q_{\mathrm{in}}\)};
  \node[anchor=north east,fill=shell,inner sep=1.1pt] at (5.13,3.55) {\(Q_{\mathrm{out}}\)};
  \node[anchor=south,fill=shell,inner sep=1.2pt] at (2.6,2.93) {\(P\)};
  \fill[accent] (.83,.68) circle (2.3pt);
  \fill[accent] (4.32,2.91) circle (2.3pt);
  \draw[ink,fill=white,line width=.7pt] (.83,2.91) circle (2.3pt);
  \draw[ink,fill=white,line width=.7pt] (4.32,.68) circle (2.3pt);
  \node[accent,anchor=north east] at (.81,.67) {\(+\)};
  \node[accent,anchor=south east] at (4.26,2.93) {\(+\)};
  \node[anchor=south east] at (.81,2.92) {\(-\)};
  \node[anchor=north west] at (4.34,.67) {\(-\)};
  \node[accent,anchor=north] at (.65,-.19) {\(E_1^-\)};
  \node[accent,anchor=north] at (4.55,-.19) {\(E_1^+\)};
  \node[accent,anchor=east] at (-.20,.48) {\(E_2^-\)};
  \node[accent,anchor=east] at (-.20,3.12) {\(E_2^+\)};
\end{scope}
\begin{scope}[shift={(6.5,0)}]
  \EAheading{(b) Positive corners}{Both coordinates averaged: \(\frac{1}{\delta_1\delta_2}\)}
  \EAbase
  \foreach \l/\r in \EAleftparts {%
    \foreach \b/\t in \EAbottomparts {\fill[support] (\l,\b) rectangle (\r,\t);}}
  \foreach \l/\r in \EArightparts {%
    \foreach \b/\t in \EAtopparts {\fill[support] (\l,\b) rectangle (\r,\t);}}
  \EAborders
  \EAsets
  \node at (2.6,1.8) {\(Q_{\mathrm{in}}\)};
  \node[font=\footnotesize,accent,anchor=north] at (2.6,-.18)
    {\(E_1^-\times E_2^-\quad\cup\quad E_1^+\times E_2^+\)};
\end{scope}
\begin{scope}[shift={(0,-5.55)}]
  \EAheading{(c) Vertical edges}{First coordinate averaged: \(\frac{1}{\delta_1}\)}
  \EAbase
  \foreach \l/\r in \EAleftparts {\fill[support] (\l,0) rectangle (\r,3.6);}
  \foreach \l/\r in \EArightparts {\fill[support] (\l,0) rectangle (\r,3.6);}
  \EAborders
  \node at (2.6,1.8) {\(Q_{\mathrm{in}}\)};
  \node[font=\footnotesize,accent,anchor=north] at (2.6,-.18)
    {\((E_1^-\cup E_1^+)\times[A_2,B_2]\)};
\end{scope}
\begin{scope}[shift={(6.5,-5.55)}]
  \EAheading{(d) Horizontal edges}{Second coordinate averaged: \(\frac{1}{\delta_2}\)}
  \EAbase
  \foreach \b/\t in \EAbottomparts {\fill[support] (0,\b) rectangle (5.2,\t);}
  \foreach \b/\t in \EAtopparts {\fill[support] (0,\b) rectangle (5.2,\t);}
  \EAborders
  \node at (2.6,1.8) {\(Q_{\mathrm{in}}\)};
  \node[font=\footnotesize,accent,anchor=north] at (2.6,-.18)
    {\([A_1,B_1]\times(E_2^-\cup E_2^+)\)};
\end{scope}
\end{tikzpicture}
\endgroup
\caption{Averaging the rectangle law~\eqref{eq:endpoint-law} over the admissible endpoints.
The endpoint sets \(E_i^\pm\) are shown schematically.
(a) Every sampled rectangle contains \(Q_{\mathrm{in}}\) and lies in
\(Q_{\mathrm{out}}\).
(b) Averaging the two positive corners integrates over the two indicated
endpoint products.
(c,d) The absolute edge integrals are bounded by the indicated vertical
and horizontal strips. The integration regions in (b--d) lie between
the two rectangles, up to boundary lines. These regions may overlap,
and their bounds are added.}
\label{fig:endpoint-averaging}
\end{figure}

\begin{proof}
Choose a rectangle \(P\) with endpoints
\(u_-\in E_1^-\), \(u_+\in E_1^+\),
\(v_-\in E_2^-\), and \(v_+\in E_2^+\).
Every such rectangle contains \(Q_{\mathrm{in}}\) and is contained
in \(Q_{\mathrm{out}}\) (Figure~\ref{fig:endpoint-averaging}). Since \(g\) and \(\rho\) are nonnegative,
\begin{equation}\label{eq:endpoint-fixed-mass}
\begin{aligned}
 \int_{Q_{\mathrm{in}}}\rho\dd u\dd v
 &\le\Delta_Pg-\mathcal F(P)\\
 &\le g(u_+,v_+)+g(u_-,v_-)+|\mathcal F(P)|.
\end{aligned}
\end{equation}
The apparent preference for one diagonal in the angle estimates reflects
the normalization in Lemma~\ref{lem:product}. If \(g=\omega\), we retain
the angles at the northeast and southwest corners. If \(g=\pi-\omega\circ T\),
we retain the supplements of the angles at the northwest and southeast
corners in the original coordinates. The reflection puts the two cases
in the same positive-corner convention. In either case the normalized
angle can approach zero, so we drop the two subtracted corner values.

We now average over the four endpoints, independently and with
normalized Lebesgue measure on each of the sets \(E_i^\pm\).
Write \(D=Q_{\mathrm{out}}\setminus Q_{\mathrm{in}}\) and denote the
average by \(\langle\cdot\rangle\).
\emph{Corners.} The two positive corners range over disjoint subsets
of \(S_1\times S_2\) in \(D\), up to boundary lines. Hence
\begin{align*}
 \bigl\langle g(u_+,v_+)+g(u_-,v_-)\bigr\rangle
 &=\frac{1}{\delta_1\delta_2}
   \left(\int_{E_1^+\times E_2^+}g\dd u\dd v+
         \int_{E_1^-\times E_2^-}g\dd u\dd v\right)\\
 &\le\frac{A_0}{\delta_1\delta_2}\int_D\rho\dd u\dd v.
\end{align*}

\emph{Edges.} Bound the absolute vertical flux by the integrals of \(|H|\)
along the two vertical edges of \(P\), extending each to the full height
of \(Q_{\mathrm{out}}\). Averaging gives
\begin{align*}
 \left\langle\left|\int_{v_-}^{v_+}
      [H(u_+,v)-H(u_-,v)]\dd v\right|\right\rangle
 &\le\frac{1}{\delta_1}
       \int_{(E_1^-\cup E_1^+)\times[A_2,B_2]}|H|\dd u\dd v\\
 &\le\frac{B_0}{\delta_1}\int_D\rho\dd u\dd v.
\end{align*}
The two vertical strips are disjoint and contained in \(D\) up to
boundary lines. Averaging over the horizontal edges similarly gives
\(\frac{B_0}{\delta_2}\int_D\rho\dd u\dd v\).
Averaging \eqref{eq:endpoint-fixed-mass} and using these estimates gives
\eqref{eq:endpoint-shell}.
\end{proof}

\subsection{Exponential decay by iteration.} \label{sec:exponential}
We construct a family of nested rectangles by measuring the outward
movement of their sides in terms of the lengths of the selected sets
traversed.

Under the hypotheses of Lemma~\ref{lem:endpoint-averaging},
write \(m_i=|S_i|>0\), and let \([c_i,d_i]\) be the full coordinate interval
of \(Q\). The normalized cumulative functions and their quantile functions are
\[
 F_i(x)=\frac{|S_i\cap[c_i,x]|}{m_i},\qquad
 x_i(p)=\inf\{x\in[c_i,d_i]:F_i(x)\ge p\},\quad 0<p<1.
\]
Each \(F_i\) is continuous and nondecreasing from \(0\) to \(1\), so
\(F_i(x_i(p))=p\), and the cuts at distinct levels are strictly ordered.
We use these quantile coordinates to choose cuts
\(x_i^\pm(t)=x_i(\tfrac12\pm t)\) for \(0<t<1/2\).
Let \(Q_t=[x_1^-(t),x_1^+(t)]\times[x_2^-(t),x_2^+(t)]\) and
\(I(t)=\int_{Q_t}\rho\dd u\dd v\). The rectangles are nested, and
their side lengths are at least \(2tm_i\).
Between \(Q_t\) and \(Q_{t+h}\), for \(0<t<t+h<1/2\), each of
the two admissible endpoint sets in direction \(i\) has measure
\(\delta_i=hm_i\). Lemma~\ref{lem:endpoint-averaging} yields
\begin{equation}\label{eq:endpoint-step}
\begin{aligned}
 I(t)&\le q(h)\bigl(I(t+h)-I(t)\bigr),\\
 q(h)&=\frac{A_0}{h^2m_1m_2}
 +\frac{B_0}{hm_1}+\frac{B_0}{hm_2}.
\end{aligned}
\end{equation}
Thus at each outward step,
\[
 I(t+h)\ge\left(1+\frac1{q(h)}\right)I(t).
\]

Starting at \(t=1/4\), we can take \(n=\lfloor1/(8h)\rfloor\) steps
while staying within \(t\le3/8\), giving
\[
 I(1/4)\le\left(1+\frac1{q(h)}\right)^{-n}I(1/4+nh).
\]
Smaller values of \(h\) allow more steps but give a smaller growth factor
at each step. In our applications it suffices to choose \(h\) so that
\(q(h)\le1\). We then have
\begin{equation}\label{eq:endpoint-iteration}
 I(1/4)\le 2^{-n}I(1/4+nh)
             \le 2^{-n}\int_Q\rho\dd u\dd v.
\end{equation}
If no \(h\le1/8\) satisfies \(q(h)\le1\), we have \(n=0\) and
\eqref{eq:endpoint-iteration} reduces to the trivial bound on the inner
mass. To obtain many doubling steps, the selected lengths \(m_i\) must
be large enough relative to \(A_0,B_0\).

\begin{proof}[Proof of Propositions~\ref{thm:one-sided} and~\ref{thm:square}]
On \(Q=[0,s_1]\times[0,s_2]\), the one-sided rectangle law~\eqref{eq:one-sided-law} implies
\(\Delta_P\omega\ge0\). Apply Lemma~\ref{lem:product} with
\(\eta=0\) and \(N=8\). In the reflected case,
\[
 \sin g=\sin\omega\circ T,\qquad \Delta_Pg=\Delta_{T(P)}\omega.
\]
Thus in either case \(g\) satisfies~\eqref{eq:one-sided-law} and
takes values in \([\varepsilon,\pi-\varepsilon]\).

Writing \(m_i=|S_i|\), we have
\(m_1m_2\ge s_1s_2/512\) and \(\sin g\ge c_\theta g\) on
\(S_1\times S_2\). Apply the iteration following
Lemma~\ref{lem:endpoint-averaging} with
\(\rho=w_0\sin g\), \(H=J=0\), \(A_0=(w_0c_\theta)^{-1}\), and
\(B_0=0\). Choose
\[
 h=(w_0c_\theta m_1m_2)^{-1/2},
\]
so \(q(h)=1\). The iteration~\eqref{eq:endpoint-iteration}
gives \(I(1/4)\le 2^{-n}\int_Q\rho\dd u\dd v\), where
\(n=\lfloor1/(8h)\rfloor\). The sides of
\(Q_{1/4}\) have lengths at least \(m_i/2\), and
\(\sin g\ge\sin\varepsilon\) everywhere on \(Q\).
Consequently,
\[
 \frac{w_0\sin\varepsilon}{4}m_1m_2
 \le I(1/4)\le2^{-n}\int_Q\rho\dd u\dd v\le2^{-n}w_0s_1s_2.
\]
Thus \(\sin\varepsilon\le2048\,2^{-n}\). Since
\(\sin\varepsilon\ge2\varepsilon/\pi\) and
\(n\ge(8h)^{-1}-1\), we obtain
\[
 \varepsilon\le1024\pi\,2^{-n}
 \le C\exp\bigl(-\alpha\sqrt{w_0s_1s_2}\bigr),
\]
where
\begin{equation}\label{eq:constants}
 C=2048\pi,\qquad
 \alpha=\frac{(\log2)\sqrt{c_\theta}}{8\sqrt{512}},\qquad
 c_\theta=\frac{\sin\theta}{\theta},\quad \theta=\frac{3\pi}{4}.
\end{equation}
Proposition~\ref{thm:square} follows by taking \(s_1=s_2=s\) and \(w_0=1\).
\end{proof}

\section{From the characteristic square to the disk estimate}\label{sec:geometry}

In this section $Y:D(R)\to\R^3$ is a $C^2$ isometric immersion. Give the disk an orientation and use the corresponding unit normal $n$. Write $S_Y=-\mathrm dn$ with tangent vectors identified via $\mathrm dY$. The first, second, and third fundamental forms are $\I$, $\II=\I(S_Y\cdot,\cdot)$, and $\III=\I(S_Y\cdot,S_Y\cdot)$.

At \(C^2\) regularity the asymptotic line fields are a priori continuous.
The classical Hartman--Wintner construction supplies the local \(C^1\)
charts, and the Hazzidakis identity (Lemma~\ref{lem:hazzidakis}) is obtained by parallel transport
and Stokes. We state the identities needed on the disk here.
Appendix~\ref{app:constant} gives the proofs at the regularity 
we need for our analysis.

\subsection{Local characteristic coordinates}

\begin{lemma}[Gauss equation on the disk]\label{lem:gauss}
For a \(C^2\) isometric immersion \(Y:D(R)\to\R^3\) of a hyperbolic
disk of curvature \(-1\), \(\det S_Y=-1\) throughout \(D(R)\).
\end{lemma}

\begin{definition}[Special coordinates]\label{def:special}
Special coordinates are an oriented $C^1$ chart $(u,v)$ on the disk with
\begin{equation}\label{eq:forms}
   \I=\mathrm du^2+2\cos\omega\,\mathrm du\,\mathrm dv+\mathrm dv^2,
   \qquad \II=2\sin\omega\,\mathrm du\,\mathrm dv
\end{equation}
for a continuous angle $\omega\in(0,\pi)$. The coordinate curves
are unit-speed asymptotic curves: their tangent directions are null
for the second fundamental form.
\end{definition}

Even though the shape operator is only continuous, special charts
exist near every point by the Hartman--Wintner construction
\cite[(iii), (iv), (vi), pp.~152--153 and 156--161]{HW}, with the sign
of \(\II\) normalized as in Klotz Milnor \cite[p.~528, (1.2)]{TKM}.
Appendix~\ref{app:chebyshev} gives the construction and proves
directly the mixed-derivative property needed for
Lemma~\ref{lem:hazzidakis}.

\begin{lemma}[Local asymptotic Chebyshev coordinates]\label{lem:chebyshev}
Let \(Y:D(R)\to\R^3\) be a \(C^2\) isometric immersion of a hyperbolic
disk of curvature \(-1\). Every point of \(D(R)\) has a special coordinate chart. In its
parametrization \(X=Y\circ(u,v)^{-1}\), the two mixed partial
derivatives of \(X\) exist, agree, and are continuous and normal
to the surface.
\end{lemma}

The normal mixed derivative means that along a curve in one
asymptotic family, the unit tangent to the other family is parallel.
Summing the turning contributions along the four edges gives the
rectangle form of sine--Gordon.

\begin{lemma}[Hazzidakis identity]\label{lem:hazzidakis}
In a special coordinate chart with the continuous normal mixed derivative
of Lemma~\ref{lem:chebyshev}, the angle satisfies \eqref{eq:H}
on every closed characteristic rectangle $P$ in the chart.
\end{lemma}

At \(C^2\) immersion regularity this is the identity of Hartman and
Wintner \cite[(ix), pp.~164--165]{HW}; see Appendix~\ref{app:hazzidakis}.

\subsection{Fitting a square into the intrinsic disk}

\begin{lemma}[Shape norm and flat metric]\label{lem:shape}
In a special chart the principal curvatures are $\tan(\omega/2)$ and $-\cot(\omega/2)$. Then $\mu=\|S_Y\|_{\op}\ge1$ and
\begin{equation}\label{eq:shape}
   \sin\omega=\frac2{\mu+\mu^{-1}},\qquad
   \frac{2}{1+\mu^2}\Lambda\le\I\le 2\Lambda,
   \qquad \Lambda=\tfrac12(\I+\III).
\end{equation}
In these coordinates $\Lambda=\mathrm du^2+\mathrm dv^2$. Special-coordinate transition maps on connected overlaps are translations or translations composed with a simultaneous sign change of both coordinates.
\end{lemma}

How large a characteristic square fits inside the intrinsic disk?
In intrinsic normal coordinates the disk is a ball of radius \(R\),
while in special coordinates a characteristic square is Euclidean for
\(\Lambda\). The comparison \(\I\le 2\Lambda\) bounds intrinsic speed
along flat geodesics, giving them enough room to reach the square
from the center.

To put the whole square in one special chart, we use flat parallel
transport to match the coordinate coframes of overlapping charts.
Integrating the resulting closed forms gives a developing map, with
simple connectivity ensuring path independence at both steps. Along
a flat geodesic, the developing coordinates change linearly in time,
so the map recovers the initial vector from the time-one endpoint.

\begin{lemma}[Closed squares inside the open disk]\label{lem:disk-square}
For every $0<L<R/2$ the disk contains the image of $[-L,L]^2$ in a single special chart, centered at the disk center $p_0$. In particular the angle is continuous on the closed square and satisfies \eqref{eq:H} on every closed subrectangle $P\subset[-L,L]^2$.
\end{lemma}

\begin{proof}
The special atlas of Lemma~\ref{lem:shape} defines a smooth flat metric
\(\Lambda\) on the disk in a smooth structure \(C^1\)-related to the
original one. A unit-speed \(\Lambda\)-geodesic \(\gamma\) from \(p_0\)
has intrinsic speed at most \(\sqrt2\) by \eqref{eq:shape}, so
\(d_{\I}(p_0,\gamma(t))\le\sqrt2\,t\). If its maximal forward time were
\(T<R/\sqrt2\), the geodesic would stay in the compact intrinsic closed
subdisk of radius \(\sqrt2 T<R\). Its lifted trajectory would stay in
the compact \(\Lambda\)-unit tangent bundle over that subdisk, so the
smooth geodesic equation would extend it past \(T\).

Thus \(\exp^\Lambda_{p_0}\) is defined on the open flat tangent ball of
radius \(R/\sqrt2\). Choose the ordered orthonormal basis at \(p_0\)
given by the coordinate vectors of a special chart. In this basis the
square \([-L,L]^2\) fits inside the tangent ball since its half-diagonal
is \(\sqrt2 L<R/\sqrt2\).

Transport the dual coframe at \(p_0\) throughout the disk. Subdivide a
fixed-endpoint homotopy into pieces lying in special charts. Transport
around each piece is trivial, and the shared edges cancel when the
pieces are combined. Thus transport is homotopy invariant, and simple
connectivity gives a global parallel coframe \((\eta^1,\eta^2)\).
In each connected special chart it is
\(\pm(\mathrm du,\mathrm dv)\) by Lemma~\ref{lem:shape}. These forms are
closed and therefore exact on the disk. Set
\(\Psi_i(p)=\int_{p_0}^p\eta^i\) and \(\Psi=(\Psi_1,\Psi_2)\).

For \(\gamma_w(t)=\exp^\Lambda_{p_0}(tw)\), the derivative of
\(\Psi_i(\gamma_w(t))\) is \(\eta^i(\dot\gamma_w(t))=\eta^i_{p_0}(w)\),
since the coframe and the geodesic velocity are parallel. Integrating
up to time one gives, in the chosen basis,
\[
   \Psi\bigl(\exp^\Lambda_{p_0}w\bigr)=w,
   \qquad |w|<R/\sqrt2.
\]
This identity and its differential make \(\Psi\) the inverse chart on
the image of the tangent ball. It is a special chart since
\(\mathrm d\Psi_i=\eta^i\), and its coordinate image contains a
neighborhood of the closed square. Near each point, the coordinates
are those of Lemma~\ref{lem:chebyshev} with the origin shifted and
possibly both axes reversed. The mixed derivative takes one derivative
along each axis, so the two minus signs from reversing the axes cancel.
The mixed derivative is therefore continuous and normal in this chart
as well. Lemma~\ref{lem:hazzidakis} gives
\eqref{eq:H} on each closed subrectangle \(P\subset[-L,L]^2\).
\end{proof}

\subsection{The disk estimate and its scale}\label{sec:transfer}
To apply the square estimate (Proposition~\ref{thm:square}) to an intrinsic disk of radius \(R\),
we use the preceding two lemmas. Lemma~\ref{lem:disk-square} gives
characteristic squares of side arbitrarily close to \(R\).
Lemma~\ref{lem:shape} converts a bound on the shape norm into a lower
bound for the angle and its supplement on each square.

\begin{proof}[Proof of Theorem~\ref{thm:disk}]
Take \(C\) and \(\alpha\) from Proposition~\ref{thm:square}. The claim
holds immediately when \(M(Y)=\infty\). Otherwise write \(M=M(Y)\).
Lemma~\ref{lem:shape} gives \(1\le\mu\le M\) pointwise, and hence
\[
 \min\{\omega,\pi-\omega\}\ge\sin\omega\ge\frac1\mu\ge\frac1M.
\]
For each \(0<L<R/2\), translate the square furnished by
Lemma~\ref{lem:disk-square} to \([0,2L]^2\) and apply
Proposition~\ref{thm:square} with \(\varepsilon=1/M\). This gives
\[
 \frac1M\le C e^{-2\alpha L}.
\]
Letting \(L\uparrow R/2\) proves the theorem.
\end{proof}

\begin{corollary}[Constant negative curvature]\label{cor:scale}
Let $Y$ be a $C^2$ isometric immersion of an open geodesic disk of radius $R$ in the complete simply connected plane of curvature $K=-\kappa^2<0$. If $A$ is its intrinsic area, the same lower bound can be written in terms of either $R$ or $A$:
\[
    \frac{M(Y)}{\kappa}\ge C^{-1}e^{\alpha\kappa R}
      =C^{-1}\exp\!\left(\alpha\operatorname{arcosh}\!\left(1+\frac{|K|A}{2\pi}\right)\right),
\]
with the constants from Theorem~\ref{thm:disk}.
\end{corollary}
\begin{proof}
Set \(X=\kappa Y\) and equip the domain with the scaled metric
\(\kappa^2\I\). Its Gaussian curvature is \(-1\), the radius of the disk
is \(\kappa R\), and \(M(X)=M(Y)/\kappa\). Applying Theorem~\ref{thm:disk}
to \(X\) gives the radius form of the bound.

In geodesic polar coordinates for curvature \(-\kappa^2\), the area element
is \(\kappa^{-1}\sinh(\kappa r)\dd r\dd\varphi\). Thus
\[
 A=\frac{2\pi}{\kappa^2}\bigl(\cosh(\kappa R)-1\bigr).
\]
Solving for \(\kappa R\) and substituting into the radius bound gives the
area form.
\end{proof}

\section{Smooth disks of variable negative curvature}\label{sec:variable}
For variable negative curvature, peak curvature need not grow with the
disk radius, and even the sign condition \(\omega_{uv}\ge0\) in asymptotic
coordinates can fail.

\begin{example}[Quadratic saddle]\label{ex:quadratic-saddle}
For a graph \(Y(u,v)=(u,v,w(u,v))\), put \(W=\sqrt{1+|\nabla w|^2}\),
with the gradient taken in the \((u,v)\)-plane. The upward normal
is \(n=(-w_u,-w_v,1)/W\), so the second fundamental form has
coefficients \(\II_{ij}=Y_{ij}\cdot n=w_{ij}/W\).

Take \(w(u,v)=uv\). Then \(W=\sqrt{1+u^2+v^2}\) and
\(\II=2\,du\,dv/W\), so the coordinate rulings are asymptotic.
Their angle is given by
\[
 Y_u=(1,0,v),\qquad Y_v=(0,1,u),\qquad
 \cos\omega=\frac{uv}{\sqrt{(1+v^2)(1+u^2)}} .
\]
In these coordinates \(\I=\mathrm{Id}+\nabla w\otimes\nabla w\),
so \(\det\I=W^2\) and \(\I\ge\mathrm{Id}\). Hence
\[
 K=\frac{\det\II}{\det\I}=-W^{-4},
 \qquad \|S_Y\|_{\op}\le W^{-1}.
\]
The induced metric is complete since \(\I\ge\mathrm{Id}\).
At the origin \(\I=\mathrm{Id}\) and the principal curvatures are
\(\pm1\). Thus \(K\) and the shape norm tend to zero at infinity,
but the peak \(M\) is \(1\) on every intrinsic disk centered at
the origin. Differentiating the angle gives
\[
 \omega_u=-\frac{v}{(1+u^2)W},
 \qquad \omega_{uv}=-W^{-3}<0 .
\]
In these ruling coordinates the sign is opposite to that in
\(\omega_{uv}=\sin\omega\) for \(K=-1\) in the unit-speed coordinates of
Section~\ref{sec:geometry}.
\end{example}

\subsection{The signed rectangle formula}

To derive the angle law for variable curvature, let \(Y(u,v)\) be a smooth
asymptotic parametrization, write \(K=-k^2\) with \(k>0\), and put
\(\ell=\log k\). Define the coordinate speeds and unit tangent fields by
\[
 A=|Y_u|,\quad B=|Y_v|,\quad
 X_1=Y_u/A, \quad X_2=Y_v/B.
 \]
In the notation of Rogers and Schief \cite[\S1.1]{RogersSchief2002},
$(a,b)=(kA,kB)$.

We further define
\[
 c=\cos\omega = \langle X_1,X_2 \rangle,\quad s=\sin\omega,\quad
 p=D_1\ell,\quad q=D_2\ell,
\]
where $D_i$ denotes differentiation along $X_i$. Use the orientation determined
by the chart, and denote by \(X^\perp\) the rotation of a tangent vector \(X\)
by \(+\pi/2\). The signed geodesic curvature of the coordinate curves oriented
by \(X_i\) is
\[
 g_i=\langle\nabla_{X_i}X_i,X_i^\perp\rangle.
\]
The Codazzi equations
\cite[\S1.1, (1.21)--(1.22)]{RogersSchief2002} give the speed laws
\begin{equation}\label{eq:vc-speeds}
 D_2\log A=-(q+cp)/2,\qquad D_1\log B=-(p+cq)/2.
\end{equation}
Define the flux components \(H=Bsp/2\) and \(J=Asq/2\). In our chart
orientation, Efimov's signed turning formulas \cite[pp.~9, 23--24]{Efimov1966}
take the form
\begin{align}
 Ag_1&=-\omega_u+J, & Bg_2&=\omega_v-H.\label{eq:vc-turning}
\end{align}
A derivation is given in Appendix~\ref{app:variable}.

We now derive the signed rectangle identity of Section~\ref{sec:square}
with \(g=\omega\) and \(\rho=k^2AB\sin\omega\).
On a closed characteristic rectangle $P$, the interior angles are $\omega$ at the southwest and northeast corners, and $\pi-\omega$ at the other two corners. The four exterior turns therefore sum to $2\pi-\Delta_P\omega$. With the boundary positively oriented, Gauss--Bonnet in the pulled-back metric gives
\begin{equation}\label{eq:vc-gb}
 \int_P k^2\dd A=\int_{\partial P}k_g\dd s-\Delta_P\omega.
\end{equation}
Using Green's theorem and the turning formulas~\eqref{eq:vc-turning},
\begin{align*}
 \int_{\partial P} k_g\dd s
 &=\int_{\partial P}(Ag_1\,\dd u+Bg_2\,\dd v)\\
 &=\int_P\bigl[\partial_u(Bg_2)-\partial_v(Ag_1)\bigr]\,\dd u\,\dd v\\
 &=2\Delta_P\omega-\int_P(H_u+J_v)\,\dd u\,\dd v .
\end{align*}
Combining the two identities gives
\begin{equation}\label{eq:vc-signed-rectangle}
 \Delta_P\omega=\int_P k^2\dd A+\mathcal F(P),
\end{equation}
where \(\mathcal F(P)\) is the flux defined in \eqref{eq:vc-flux}, equivalently
\[
 \mathcal F(P)=\int_P(H_u+J_v)\dd u\dd v.
\]
Dividing the rectangle identity~\eqref{eq:vc-signed-rectangle} by the coordinate area of \(P\) and shrinking
\(P\) to a point gives Bianchi's angle equation \cite[\S~1.1, (1.23)]{RogersSchief2002}
\begin{equation}\label{eq:vc-angle}
 \omega_{uv}=k^2AB\sin\omega+H_u+J_v.
\end{equation}
When \(k\) is constant, \(H=J=0\), and in unit-speed coordinates
\((A=B=1)\) this reduces to the sine--Gordon equation with coefficient \(k^2\).
Since \(|p|,|q|\le|\nabla\ell|\), the definitions of \(H,J\) give
\begin{equation}\label{eq:vc-flux-pointwise}
 |H|\le\tfrac12 LB\sin\omega,\qquad |J|\le\tfrac12 LA\sin\omega
\end{equation}
wherever \(|\nabla\ell|\le L\).

\subsection{A characteristic square}

To apply the endpoint-averaging lemma (Lemma~\ref{lem:endpoint-averaging}), we need a characteristic square on which both
coordinate speeds are bounded above and away from zero. For an intrinsic disk
\(D(R)\), put
\[
 L(R)=\sup_{D(R)}|\nabla\ell|,
\]
with \(L(R)^{-1}=\infty\) when \(L(R)=0\).

\begin{lemma}[A characteristic square in a smooth normal disk]\label{lem:vc-square}
Let \(D(R)\) be a normal open intrinsic disk of finite radius \(R>0\), so that
the centered exponential map is a diffeomorphism from the open tangent ball
of radius \(R\) onto \(D(R)\). Suppose \(Y:D(R)\to\R^3\) is a smooth isometric
immersion with \(K=-k^2\), \(k>0\), and \(L(R)<\infty\). Put
\[
 r=\tfrac18\min\{R,L(R)^{-1}\}.
\]
There is a smooth local diffeomorphism \(G\) from a neighborhood of
\([-r,r]^2\) into \(D(R)\), taking \((0,0)\) to the center. The coordinate
curves of \(Y\circ G\) are asymptotic, with speeds satisfying
\[
 \tfrac12\le A,B\le2\qquad\text{on }[-r,r]^2.
\]
\end{lemma}

The proof is given in Appendix~\ref{app:vc-square}.

\subsection{Quadratic estimate.}
As in Section~\ref{sec:proof-strategy}, a single application of the rectangle identity~\eqref{eq:vc-signed-rectangle} gives a quadratic estimate.
Under the hypotheses of Lemma~\ref{lem:vc-square}, suppose that
\(k\ge\kappa>0\) on \(D(R)\), and put \(L=L(R)\), \(M=M(Y)\).
On the characteristic square \(P=[-r,r]^2\) from Lemma~\ref{lem:vc-square},
let \(\omega\) be the angle between the coordinate directions. Define the mass density
\begin{equation}\label{eq:vc-density}
 \psi=k^2AB\sin\omega,
\end{equation}
so that \(\int_P k^2\dd A=\int_P\psi\dd u\dd v\).
Assume first that \(M<\infty\).
The principal curvatures \(\lambda_1,-\lambda_2\), with
\(\lambda_1,\lambda_2>0\), satisfy
\(\lambda_1\lambda_2=k^2\), and the mean curvature has magnitude
\(k|\cot\omega|\) in asymptotic coordinates
\cite[p.~20, (1.20)]{RogersSchief2002}. Thus
\[
 (\lambda_1+\lambda_2)^2
 =(\lambda_1-\lambda_2)^2+4\lambda_1\lambda_2
 =\frac{4k^2}{\sin^2\omega}.
\]
Since \(\lambda_1+\lambda_2\le2M\),
\begin{equation}\label{eq:vc-sin}
 \sin\omega=\frac{2k}{\lambda_1+\lambda_2}
 \ge\frac{\kappa}{M}.
\end{equation}
Combining the angle bound~\eqref{eq:vc-sin} with the speed bounds in Lemma~\ref{lem:vc-square} gives
\begin{equation}\label{eq:vc-m-lower}
 \psi\ge\tfrac14\kappa^2\sin\omega\ge\frac{\kappa^3}{4M}
 \qquad\text{on }P.
\end{equation}
By \eqref{eq:vc-flux-pointwise} and Lemma~\ref{lem:vc-square}, \(|H|,|J|\le L\), so
\eqref{eq:vc-flux} gives \(|\mathcal F(P)|\le8Lr\le1\). Since \(0<\omega<\pi\), we have \(|\Delta_P\omega|<2\pi\).
The rectangle identity~\eqref{eq:vc-signed-rectangle} gives
\[
 \frac{\kappa^3r^2}{M}\le\int_P\psi\dd u\dd v
 =\Delta_P\omega-\mathcal F(P)
 \le|\Delta_P\omega|+|\mathcal F(P)|\le2\pi+1.
\]
Thus
\begin{equation}\label{eq:vc-quadratic}
 \frac M\kappa\ge\frac{(\kappa r)^2}{2\pi+1}.
\end{equation}
The bound also holds for \(M=\infty\).
Up to absolute constants, this has the form of the constant-curvature
quadratic estimate~\eqref{eq:quadratic} with \(\kappa R\) replaced by \(\kappa r\).
The effective length \(r\) is set by the disk radius $R$ when \(RL(R)\le1\),
and by the curvature-variation length \(L(R)^{-1}\) otherwise.
We next show that the exponential estimate of Theorem~\ref{thm:disk} extends on this same scale.
\subsection{An exponential bound by endpoint averaging}\label{sec:vc-exp}

\begin{theorem}[Exponential bound on a normal disk]\label{prop:vc-exp}
Let \(D(R)\) be a normal open intrinsic disk of finite radius \(R>0\),
and let \(Y:D(R)\to\R^3\) be a smooth isometric immersion with \(K=-k^2\),
\(k\ge\kappa>0\), and \(L(R)<\infty\). Put
\[
 M=M(Y),\qquad r=\tfrac18\min\{R,L(R)^{-1}\},
\]
with \(L(R)^{-1}=\infty\) when \(L(R)=0\). Then there exist absolute constants
\(c,C>0\) such that
\begin{equation}\label{eq:vc-exp}
 \frac M\kappa\ge C^{-1}\exp(c\kappa r).
\end{equation}
\end{theorem}

How does the signed flux affect the argument of Section~\ref{sec:square}?
We first shrink the characteristic square by a fixed factor so that the flux
through every subrectangle is small enough to apply the product-selection lemma
(Lemma~\ref{lem:product}). The pointwise bounds~\eqref{eq:vc-flux-pointwise},
together with the curvature bound and the speed bounds in Lemma~\ref{lem:vc-square}, control the flux components in
terms of \(k^2AB\sin\omega\) and allow us to apply the iteration following
Lemma~\ref{lem:endpoint-averaging}. The signed rectangle identity~\eqref{eq:vc-signed-rectangle}
bounds the total mass of the square, and the estimate~\eqref{eq:vc-sin}
bounds the mass of the innermost rectangle from below.

\begin{proof}
Write \(L=L(R)\) and \(r_1=r/8\). We prove \eqref{eq:vc-exp} with
\(C=2\) and \(c=(\log2)/2^{15}\). The case \(M=\infty\) is immediate.
Since the absolute principal curvatures have product \(k^2\), we have
\(M/\kappa\ge1\), which gives the desired bound when \(\kappa r\le2^{15}\).
We may therefore assume \(M<\infty\) and \(\kappa r\ge2^{15}\), equivalently
\(\kappa r_1\ge2^{12}\). Since \(8Lr\le1\le\kappa r\), we also have
\(L\le\kappa/8\).

\emph{The characteristic square.}
Lemma~\ref{lem:vc-square} gives an asymptotic local
diffeomorphism \(G\) from a neighborhood of \([-r,r]^2\) into
\(D(R)\), with \(\tfrac12\le A,B\le2\) on the square.
All geometric quantities are pulled back by \(G\) to the parameter square.
The signed rectangle formula~\eqref{eq:vc-signed-rectangle} holds for the pulled-back metric
even when \(G\) revisits points in the disk.
Put \(Q=[-r_1,r_1]^2\) and use the mass density \(\psi\) from~\eqref{eq:vc-density}, where
\(0<\omega<\pi\) is the angle between the coordinate directions.
Thus \(\int_Pk^2\dd A=\int_P\psi\dd u\dd v\), and the lower bound
\eqref{eq:vc-m-lower} holds on \(Q\). By \eqref{eq:vc-flux-pointwise} and Lemma~\ref{lem:vc-square},
\begin{equation}\label{eq:vc-HJ-m}
 |H|,|J|\le L,\qquad |H|,|J|\le\frac{L}{\kappa^2}\,\psi.
\end{equation}
Every closed subrectangle \(P\subset Q\) has coordinate perimeter at most \(8r_1\).
Thus \eqref{eq:vc-flux} gives
\begin{equation}\label{eq:vc-small-flux}
 |\mathcal F(P)|\le8Lr_1=Lr\le\tfrac18.
\end{equation}
Since \(|\Delta_Q\omega|<2\pi\), \eqref{eq:vc-signed-rectangle} gives
\begin{equation}\label{eq:vc-m-upper}
 \int_Q\psi\dd u\dd v<2\pi+\tfrac18.
\end{equation}

\emph{A product set.} The signed rectangle formula~\eqref{eq:vc-signed-rectangle} and the flux bound~\eqref{eq:vc-small-flux}
give \(\Delta_P\omega\ge-1/8\). Apply Lemma~\ref{lem:product} with
\(\eta=1/8\) and \(N=16\), since
\[
 \frac{\pi}{8}+\frac38<\frac{\pi}{4}.
\]
We obtain compact sets \(S_i\subset[-r_1,r_1]\) with
\[
 |S_1|\ge r_1/64,\qquad |S_2|\ge r_1/4.
\]
In the case \(g=\pi-\omega\circ T\), where \(T(u,v)=(u,-v)\),
pull back \(k,A,B,\psi,H\) under \(T\) and replace \(J\) by
\(-J\circ T\). By a change of
variables in \eqref{eq:vc-flux}, the transformed flux through \(P\)
equals the original flux through \(T(P)\). Since
\(\Delta_Pg=\Delta_{T(P)}\omega\), the signed rectangle formula~\eqref{eq:vc-signed-rectangle}, the
total mass bound~\eqref{eq:vc-m-upper}, and the pointwise bounds~\eqref{eq:vc-HJ-m} and~\eqref{eq:vc-m-lower} are preserved. We keep the
notation \(\omega,\psi,H,J\) for the resulting data, with
\(\omega\le\theta\) on \(S_1\times S_2\).

\emph{The iteration.} Use the iteration following Lemma~\ref{lem:endpoint-averaging} with
\(g=\omega\) and \(\rho=\psi\). On the product,
\(\omega\le\sin\omega/c_\theta\le4\psi/(c_\theta\kappa^2)\), and
\eqref{eq:vc-HJ-m} controls the flux coefficients on \(Q\). Thus we may take
\[
 A_0=\frac4{c_\theta\kappa^2},\qquad B_0=\frac L{\kappa^2}.
\]
Writing \(m_i=|S_i|\), choose \(h=512/(\kappa r_1)\). Then
\(\delta_i=hm_i\ge8/\kappa\), and the
coefficient in \eqref{eq:endpoint-step} satisfies
\[
 \frac{A_0}{\delta_1\delta_2}
 +B_0\left(\frac1{\delta_1}+\frac1{\delta_2}\right)
 \le\frac1{16c_\theta}+\frac{L}{4\kappa}<1,
\]
since \(c_\theta=2\sqrt2/(3\pi)>1/4\) and \(L\le\kappa/8\).
The number of steps in \eqref{eq:endpoint-iteration} satisfies
\[
 n=\left\lfloor\frac{\kappa r_1}{4096}\right\rfloor
 \ge\frac{\kappa r_1}{4096}-1.
\]
The area of \(Q_{1/4}\) in the coordinate plane is at least
\(m_1m_2/4\ge r_1^2/1024\). By \eqref{eq:vc-m-lower},
\eqref{eq:endpoint-iteration} and~\eqref{eq:vc-m-upper},
\[
 \frac{\kappa^3r_1^2}{4096M}
 \le I(1/4)\le (2\pi+\tfrac18)2^{-n}.
\]
Hence
\[
 \frac M\kappa\ge
 \frac{(\kappa r_1)^2}{4096(2\pi+\tfrac18)}\,2^n
 \ge\frac12\exp\left(\frac{\log2}{2^{15}}\,\kappa r\right),
\]
where the prefactor of \(2^n\) is greater than one for
\(\kappa r_1\ge2^{12}\), and \(r_1=r/8\). This proves the theorem.
\end{proof}

\begin{corollary}[Lower bounds from subdisks]\label{cor:vc-subdisks}
Let \(Y:D(R)\to\R^3\) be a smooth isometric immersion with \(K=-k^2<0\).
For each open normal subdisk \(B=D_p(\rho)\subseteq D(R)\) of finite radius
\(\rho>0\) with
\[
 \kappa_B=\inf_B k>0,\qquad L_B=\sup_B|\nabla\log k|<\infty,
\]
put \(r_B=\tfrac18\min\{\rho,L_B^{-1}\}\), with \(L_B^{-1}=\infty\) when \(L_B=0\).
Then
\[
 M(Y)\ge C^{-1}\sup_B\left\{\kappa_B\exp(c\kappa_Br_B)\right\},
\]
where the supremum is over all such subdisks and the absolute constants
\(c,C>0\) are those in Theorem~\ref{prop:vc-exp}.
\end{corollary}

\begin{proof}
The restriction \(Y|_B\) is a smooth isometric immersion of \(B\), with
\(M(Y|_B)\le M(Y)\). Apply Theorem~\ref{prop:vc-exp} and take the supremum over
all such subdisks.
\end{proof}

The next example exhibits the crossover at \(RL(R)=1\) for a fixed metric.

\begin{example}[Crossover in the cost of immersing a disk]\label{ex:offset-bobbin}
In Minding's bobbin immersions of disks with \(K=-1\) (Example~\ref{ex:bobbin}),
the waist must get thinner as the disk radius \(R\) increases.
For a fixed metric of variable curvature, this cost can level off
at the curvature-variation scale.

Fix \(0<\varepsilon\le1\) and set \(k(s)=\operatorname{sech}(\varepsilon s)\).
To obtain a metric with Gaussian curvature \(K=-k^2\), solve
\(f''=k^2f\) with \(f(0)=1,\ f'(0)=0\). The metric
\(g_\varepsilon = \dd s^2+f(s)^2\dd\tau^2\) on the plane is complete since \(f\ge1\),
and has curvature \(-k^2\).

By Cartan--Hadamard
\cite[Theorem~12.8]{Lee2018}, the disk \(D(R)\) centered at \((0,0)\)
is normal. The distance from its center to \((s,\tau)\) is at least
\(|s|\), with equality on the central meridian. Since
\(|\nabla\log k|=\varepsilon|\tanh(\varepsilon s)|\), it follows that
\(L(R)=\varepsilon\tanh(\varepsilon R)\).
The global curvature-variation length is \(\varepsilon^{-1}\).

As in Example~\ref{ex:bobbin}, take \(\rho(s)=f(s)/b_R\), where
\(b_R=2(1+f'(R))\). On \(s\ge0\),
\[
 (f''-f')'+(f''-f')=(k^2-1)f'+2kk'f\le0,
\]
since \(f'\ge0\), \(k'\le0\) and \(k\le1\). Thus \(f''-f'\le1\),
its value at the waist, and on \(|s|\le R\) both \(|\rho'|,\rho''\le\tfrac12\).
Complete the cylindrical parametrization \(Y_R\) by taking
\(\phi=b_R\tau\) and \(z'=\sqrt{1-\rho'^2}\), with \(z(0)=0\).
The meridian has unit speed and \(\rho^2\dd\phi^2=f^2\dd\tau^2\), so the
metric is independent of \(R\). The meridional curvature has absolute value
\(\rho''/z'\le1/\sqrt3\). The absolute value of the azimuthal curvature, \(z'/\rho\), is largest
at the waist, where \(z'=1\) and \(\rho=1/b_R\). Thus \(M(Y_R)=b_R\).

Put \(R_0=\min\{R,\varepsilon^{-1}\}\). Integrating
\((f'+kf)'\le k(f'+kf)\) gives
\[
 f'(R)\le \exp\!\left(\int_0^R k(s)\,\dd s\right)\le e^{(\pi/2)R_0}.
\]
This bounds \(M(Y_R)=b_R=2(1+f'(R))\) from above.
Since \(\inf_{D(R)}k=\operatorname{sech}(\varepsilon R)\) tends to zero as
\(R\to\infty\), we apply Corollary~\ref{cor:vc-subdisks} using the concentric
subdisk \(D(R_0)\), where \(k\ge\operatorname{sech}(1)\) and \(R_0L(R_0)\le1\).
The infimum \(M_{*,\varepsilon}(R)\) over smooth isometric immersions
of \((D(R),g_\varepsilon)\) therefore satisfies, for absolute \(c,C>0\),
\[
 C^{-1}e^{c\min\{R,\varepsilon^{-1}\}}
 \le M_{*,\varepsilon}(R)
 \le 4e^{(\pi/2)\min\{R,\varepsilon^{-1}\}}.
\]
Thus, for this family of metrics, both the optimal peak curvature and that of the
constructed immersions have logarithms of order \(\min\{R,\varepsilon^{-1}\}\)
when this quantity is large.

The decay of the intrinsic curvature away from the waist allows arbitrarily
large disks to be immersed at a curvature cost comparable, on a logarithmic
scale, to that of a disk of radius \(\varepsilon^{-1}\) with \(K=-1\).
For metrics with a uniform positive lower bound on \(k\), our estimates leave
open how the peak curvature grows beyond the curvature-variation scale.
\end{example}

\section{Discussion}\label{sec:discussion}

\subsection{Finite disks and complete surfaces}

For immersions of surfaces with \(K=-1\), the area of a characteristic rectangle
\(P\) in unit-speed asymptotic coordinates satisfies
\[
 \operatorname{area}(P)=\int_P\sin\omega\,\dd u\,\dd v=\Delta_P\omega\le2\pi,
\]
by \eqref{eq:H}.
In Hilbert's argument, a complete immersion would give an exhaustion of $\mathbb{H}^2$
by such rectangles. The resulting finite area contradicts the infinite
area of the hyperbolic plane \cite{Hilbert1901,TKM}.

For finite disks with \(K=-1\), isometric immersions exist for every \(R\)
(Example~\ref{ex:bobbin}). The question is how the least possible peak
curvature grows with \(R\).
The quadratic bound \eqref{eq:quadratic} is the quantitative version of
Hilbert's argument applied to one characteristic square. The exponential
bound in Theorem~\ref{thm:disk} uses the same rectangle identity~\eqref{eq:H} to
obtain a sequence of nested rectangles in which the area at least doubles
at each outward step, as in~\eqref{eq:endpoint-iteration}, giving bounds exponential in the radius of the domain.

The area in Hilbert's argument is also the area of the Gauss map, counted
with multiplicity. For \(K=-k^2<0\), the Gauss-map area of \(P\) is
\(\int_P k^2\dd A\), the mass in the signed rectangle formula
\eqref{eq:vc-signed-rectangle}. In his nonexistence theorem for complete
surfaces with \(K\le-\kappa^2<0\), Efimov obtains an upper bound of \(4\pi\)
for the Gauss-map area of the simply connected cover
\cite[Lemmas A--C and \S40]{Efimov1964}. The intrinsic area of the cover is
infinite, so \(k\ge\kappa\) gives a contradiction.

Combining the first turning formula~\eqref{eq:vc-turning}, derived in
Appendix~\ref{app:variable}, with Bianchi's angle equation~\eqref{eq:vc-angle} gives
\[
 -\partial_v(Ag_1)=k^2AB\sin\omega+H_u.
\]
Dividing by \(AB\), expanding \(H_u\) using the speed and turning formulas
\eqref{eq:vc-speeds}--\eqref{eq:vc-turning}, and using the integrating factor
\(A^3k^{3/2}\) gives Efimov's weighted turning law in our notation,
\[
 D_2\!\left(-A^3k^{3/2}g_1\right)
 =A^3k^2\sin\omega\left[k^{3/2}-
 \operatorname{Hess}(k^{-1/2})(X_1,X_1)\right].
\]
A suitable upper bound on the Hessian of \(k^{-1/2}\) thus gives a sign for
the transverse derivative in Efimov's strip estimates
\cite[(3.8), \S3.11, and (5.III$''$)]{Efimov1966}.

The signed rectangle formula~\eqref{eq:vc-signed-rectangle} incorporates
the turning of both asymptotic families through the boundary flux. The
quadratic estimate~\eqref{eq:vc-quadratic} follows by controlling the flux
over the full characteristic square using the bounds~\eqref{eq:vc-flux-pointwise}.
For the exponential estimate~\eqref{eq:vc-exp}, the bounds~\eqref{eq:vc-HJ-m}
on \(H,J\) in terms of the mass density \(\psi\) allow us to control the
averaged flux by the mass between nested rectangles
(Lemma~\ref{lem:endpoint-averaging}). Both disk estimates use the scale of
the characteristic square in Lemma~\ref{lem:vc-square},
\[
 r=\tfrac18\min\{R,L(R)^{-1}\},
\]
with a crossover when the disk radius becomes comparable to the
curvature-variation length \(L(R)^{-1}\).

\subsection{Branched immersions and peak curvature}

What changes if the immersion is allowed to have branch points?
For a \(C^2\) immersion of negative curvature, two distinct
asymptotic lines pass through each point. For a \(C^{1,1}\) immersion
the shape operator is defined almost everywhere, and several
asymptotic sectors can meet at a branch point \cite{GSSV2016,SV2021}.
This lets wrinkles split while preserving isometry and continuity of
the tangent plane.
Evidence for a subexponential scale for peak curvature was given
in \cite[\S5]{SV2021}.

In a companion manuscript in preparation, Bormanis and Venkataramani
construct \(C^{1,1}\) isometric immersions of the same open
radius-\(R\) disks in curvature \(-1\) with
\[
 \operatorname*{ess\,sup}_{D(R)}\|S_Y\|_{\op}
 \le C_1 e^{c_1\sqrt R}
\]
for constants independent of \(R\) \cite{BVbranched}. For \(C^2\)
immersions the supremum and essential supremum agree. Comparing this upper bound with Theorem~\ref{thm:disk}, we see that on sufficiently large disks there are \(C^{1,1}\) isometric immersions
whose peak curvature is exponentially smaller in \(R\) than that of any
\(C^2\) isometric immersion.

The analytical estimates on characteristic rectangles, together with the
deductions of the disk bounds in Theorems~\ref{thm:disk} and~\ref{prop:vc-exp}
and Corollary~\ref{cor:vc-subdisks} from the characteristic-square hypotheses,
have been formalized in Lean~4 \cite{QHTLean}. The $C^1$ pullback Stokes formula~\eqref{eq:C1-stokes} and the
mixed-derivative deduction in Appendix~\ref{app:chebyshev} are also formalized. The construction of the
characteristic squares and the derivation of their geometric identities are
proved in the text.

\section*{AI Disclosure Statement}
I set the mathematical direction of this work and developed and revised its
proofs and exposition. I used generative AI tools (OpenAI's ChatGPT and
Codex, Anthropic's Claude, and Google's Gemini) to explore proof strategies,
develop and check parts of the rectangle and variable-curvature arguments,
and obtain independent reviews of selected arguments. I also used these
tools to locate references, draft and revise the exposition, prepare
Figures~\ref{fig:strip} and~\ref{fig:endpoint-averaging}, and develop the
Lean formalization. I worked through every argument in the final manuscript
and checked the references against their sources. I reviewed the
correspondence between the formal statements and the claims in the manuscript. Lean
checked the proofs of those formal statements. I take full responsibility
for the manuscript, including its correctness and citations.

\appendix
\section{Geometry in asymptotic coordinates}\label{app:constant}

Appendices~\ref{app:gauss}--\ref{app:shape} prove Lemmas~\ref{lem:gauss}, \ref{lem:chebyshev}, \ref{lem:hazzidakis} and~\ref{lem:shape} for a $C^2$ isometric immersion $Y:D(R)\to\R^3$ of a hyperbolic disk of curvature $-1$, with the conventions of Section~\ref{sec:geometry}. Appendix~\ref{app:variable} derives the signs in~\eqref{eq:vc-turning}. Appendix~\ref{app:vc-square} proves Lemma~\ref{lem:vc-square}
for smooth immersions of normal disks with \(K=-k^2<0\),
in the notation of Section~\ref{sec:variable}. At $C^2$ regularity ambient frames are only $C^1$, so we use the classical identities in integrated form, through Stokes' formula for $C^1$ maps: if $P$ is a closed coordinate rectangle, $F$ is a $C^1$ map from a neighborhood of $P$ into $\R^m$, and $\alpha$ is a smooth one-form on $\R^m$, then
\begin{equation}\label{eq:C1-stokes}
  \int_{\partial P}F^*\alpha=\int_P F^*(\mathrm d\alpha).
\end{equation}
Both sides involve only first derivatives of $F$, so \eqref{eq:C1-stokes} follows from the smooth case by approximating $F$ in $C^1$ on $P$ by convolution. It holds componentwise for vector-valued forms.

\subsection{The Gauss equation}\label{app:gauss}

\begin{proof}[Proof of Lemma~\ref{lem:gauss}]
Let $(e_1,e_2)$ be a smooth oriented orthonormal frame on $D(R)$, with coframe $(\theta^1,\theta^2)$, area form $\mathrm dA_{\I}=\theta^1\wedge\theta^2$, and connection form $\eta=\langle\nabla e_1,e_2\rangle$, so that $\nabla e_1=\eta\,e_2$ and $\nabla e_2=-\eta\,e_1$. Since the intrinsic curvature is $-1$, $\mathrm d\eta=\mathrm dA_{\I}$. In the half-plane $\{\tau>0\}$ with metric $\tau^{-2}(\mathrm d\sigma^2+\mathrm d\tau^2)$ and $e_1=\tau\partial_\sigma$, $e_2=\tau\partial_\tau$, torsion-freeness and $[e_1,e_2]=-e_1$ give $\eta=\mathrm d\sigma/\tau$.

Let $E_i=\mathrm dY(e_i)$, which is $C^1$, and $\beta_i=\langle\mathrm dE_i,n\rangle$, which is continuous. The tangential part of $\mathrm dE_i$ is $\mathrm dY(\nabla e_i)$, by differentiating inner products of coordinate tangent vectors. Hence
\begin{equation}\label{eq:frame}
   \mathrm dE_1=\eta E_2+\beta_1 n,\qquad
   \mathrm dE_2=-\eta E_1+\beta_2 n.
\end{equation}
From $E_i\cdot n=0$, $\beta_i(e_j)=\I(S_Ye_j,e_i)$, so $(\beta_1\wedge\beta_2)(e_1,e_2)=\det S_Y$. On a closed coordinate rectangle $P$, apply \eqref{eq:C1-stokes} to $b\cdot\mathrm da$ on $\R^3\times\R^3$ and $(a,b)=(E_1,E_2)$. As $E_2\cdot\mathrm dE_1=\eta$, \eqref{eq:frame} gives
\[
  \int_P\mathrm dA_{\I}=\int_{\partial P}E_2\cdot\mathrm dE_1
    =\int_P\sum_{j=1}^3\mathrm d(E_2)_j\wedge\mathrm d(E_1)_j
    =\int_P\beta_2\wedge\beta_1=-\int_P\det S_Y\,\mathrm dA_{\I}.
\]
Since $P$ is arbitrary and $\det S_Y$ is continuous, $\det S_Y=-1$.
\end{proof}

\subsection{Local asymptotic Chebyshev coordinates}\label{app:chebyshev}

\begin{proof}[Proof of Lemma~\ref{lem:chebyshev}]
We follow Hartman and Wintner \cite[pp.~152--161]{HW}, but we write their Green-formula argument for the mixed derivative in vector form, through the Lelieuvre formulas. Near a point of $D(R)$, after a rigid motion, the immersion is a graph $X=(x,y,z(x,y))$ with $z\in C^2$. Write $p=z_x$, $q=z_y$, $W=\sqrt{1+p^2+q^2}$, and $\nu=(-p,-q,1)/W=\pm n$. The metric has determinant $W^2$, and the second fundamental form for $\nu$ has matrix $W^{-1}D^2z$. The sign of $\nu$ does not affect $\det S_Y$, so Lemma~\ref{lem:gauss} gives $z_{xy}^2-z_{xx}z_{yy}=W^4$. Rotate the horizontal axes so that $z_{yy}\ne0$ near the point. Then $(x,y)\mapsto(x,q)$ is a $C^1$ local diffeomorphism, as in the proof of \cite[(iii)]{HW}. Completing the square with $\mathrm dq=z_{xy}\,\mathrm dx+z_{yy}\,\mathrm dy$ gives
\[
  z_{yy}\bigl(z_{xx}\,\mathrm dx^2+2z_{xy}\,\mathrm dx\,\mathrm dy+z_{yy}\,\mathrm dy^2\bigr)
   =\mathrm dq^2-W^4\,\mathrm dx^2,
\]
so the asymptotic vectors are those with $\mathrm dq=\pm W^2\,\mathrm dx$. On such a nonzero vector $\mathrm dx\ne0$, since $\mathrm dx=0$ would force $\mathrm dq=\mathrm dy=0$. In the variables $(x,q)$ the two slope equations have $C^1$ coefficients and distinct slopes. The $C^1$ dependence of their flows on initial data on a line $x=x_0$ gives two $C^1$ leaf labels with independent differentials \cite[(iv)]{HW}. These are coordinates $(u,v)$, named so that the family of slope $+W^2$ is tangent to $X_u$.

In these coordinates $X$ and $\nu$ are $C^1$. On asymptotic vectors $\mathrm dp\,\mathrm dx+\mathrm dq\,\mathrm dy=0$. Along $u$ this gives $q_u=W^2x_u$ and $x_u(p_u+W^2y_u)=0$ with $x_u\ne0$, and similarly along $v$ with $-W^2$:
\[
  x_u=W^{-2}q_u,\quad y_u=-W^{-2}p_u,\qquad
  x_v=-W^{-2}q_v,\quad y_v=W^{-2}p_v.
\]
With $N=(-p,-q,1)=W\nu$ and $\mathrm dz=p\,\mathrm dx+q\,\mathrm dy$, this gives $\nu\times\nu_u=W^{-2}N\times N_u=(x_u,y_u,px_u+qy_u)=X_u$. Together with the same computation along $v$, this gives the Lelieuvre formulas for $K=-1$, which are \cite[p.~47, (1.140)]{RogersSchief2002} with $\rho=1$ and $u$ and $v$ interchanged:
\begin{equation}\label{eq:cross}
   X_u=\nu\times\nu_u,\qquad X_v=-\nu\times\nu_v.
\end{equation}
For a positively oriented rectangle $P=[u_1,u_2]\times[v_1,v_2]$, sum \eqref{eq:cross} over the edges, and apply \eqref{eq:C1-stokes} to $w\times\mathrm dw$, whose exterior derivative pulls back to $2\,\nu_u\times\nu_v\,\mathrm du\wedge\mathrm dv$:
\[
    -2\Delta_P X=\int_{\partial P}(X_u\,\mathrm du-X_v\,\mathrm dv)=\int_{\partial P}\nu\times\mathrm d\nu
       =2\int_P\nu_u\times\nu_v\dd u\dd v.
\]
Dividing by $u_2-u_1\to0$ gives $X_u(u,v_2)-X_u(u,v_1)=-\int_{v_1}^{v_2}\nu_u\times\nu_v\dd v$, and dividing by $v_2-v_1\to0$ gives the analogous identity for $X_v$. Hence $\partial_vX_u=\partial_uX_v=-\nu_u\times\nu_v$, continuously. This is parallel to $\nu$, because $\nu_u$ and $\nu_v$ are tangent to the sphere at $\nu$.

So $\partial_v|X_u|^2=\partial_u|X_v|^2=0$, and on a small product chart $|X_u|=\alpha(u)$ and $|X_v|=\beta(v)$ with $\alpha,\beta>0$. As in \cite[(vi)]{HW}, set $\tilde u=\int\alpha\,\mathrm du$ and $\tilde v=\pm\int\beta\,\mathrm dv$, with the sign chosen so the chart is positively oriented. Then $|X_{\tilde u}|=|X_{\tilde v}|=1$, the mixed derivative is still continuous and normal, and $\I$ has the form~\eqref{eq:forms} with $\omega\in(0,\pi)$ the angle from $X_{\tilde u}$ to $X_{\tilde v}$. The diagonal coefficients of $\II$ vanish, so by Lemma~\ref{lem:gauss}, $-1=\det\II/\det\I=-\II_{\tilde u\tilde v}^2/\sin^2\omega$, that is, $|\II_{\tilde u\tilde v}|=\sin\omega$. On a connected chart this coefficient has constant sign. If the sign is negative, the change $(\tilde u,\tilde v)\mapsto(\tilde v,-\tilde u)$ has Jacobian $+1$. It sends the tangents to $X_{\tilde v}$ and $-X_{\tilde u}$, so $\omega\mapsto\pi-\omega$ and $\II_{12}\mapsto-\II_{\tilde u\tilde v}=\sin(\pi-\omega)$, and it changes the mixed derivative only by a sign. The resulting chart satisfies~\eqref{eq:forms}.
\end{proof}

\subsection{The Hazzidakis identity}\label{app:hazzidakis}

\begin{proof}[Proof of Lemma~\ref{lem:hazzidakis}]
This is the parallel-transport argument of \cite[(ix)]{HW}, written with the connection form $\eta$ of Appendix~\ref{app:gauss}. Measure angles from $e_1$, so that a unit vector of angle $\gamma$ is $\cos\gamma\,e_1+\sin\gamma\,e_2$. A unit field of angle $\gamma$ along a $C^1$ path has covariant derivative $(\mathrm d\gamma+\eta)(-\sin\gamma\,e_1+\cos\gamma\,e_2)$, so it is parallel exactly when $\mathrm d\gamma=-\eta$. Let $a$ and $b$ be continuous angle lifts of $X_u$ and $X_v$ on $P$. The chart is oriented, so $b-a-\omega$ is a continuous multiple of $2\pi$, hence constant. Absorb it into $a$, so that $b-a=\omega$. Along a horizontal edge $\partial_uX_v$ is normal, so its tangential part $\nabla_uX_v$ vanishes (Appendix~\ref{app:gauss}), and $b$ changes by $-\int\eta$. Along a vertical edge the same holds for $X_u$ and $a$. Going counterclockwise around $\partial P$, and writing $f_{ij}=f(u_i,v_j)$,
\[
  -\int_{\partial P}\eta
   =(b_{21}-b_{11})+(a_{22}-a_{21})+(b_{12}-b_{22})+(a_{11}-a_{12})
   =-\Delta_P(b-a)=-\Delta_P\omega.
\]
By \eqref{eq:C1-stokes} for the inverse chart map into a planar model of $D(R)$, $\mathrm d\eta=\mathrm dA_{\I}$, and $\mathrm dA_{\I}=\sin\omega\,\mathrm du\wedge\mathrm dv$ from~\eqref{eq:forms}, we get $\Delta_P\omega=\int_P\mathrm dA_{\I}=\int_P\sin\omega\dd u\dd v$.
\end{proof}

\subsection{Principal curvatures and the flat atlas}\label{app:shape}

\begin{proof}[Proof of Lemma~\ref{lem:shape}]
In a special chart, write $c=\cos\omega$, $s=\sin\omega$ and $\xi_\pm=\partial_u\pm\partial_v$. By~\eqref{eq:forms},
\[
  \I(\xi_\pm,\xi_\pm)=2(1\pm c),\qquad \II(\xi_\pm,\xi_\pm)=\pm2s,\qquad
  \I(\xi_+,\xi_-)=\II(\xi_+,\xi_-)=0.
\]
So $\xi_\pm$ are the principal directions \cite[p.~49, (1.151)]{RogersSchief2002}, and the principal curvatures are
\[
  \lambda_+=\frac{s}{1+c}=\tan\frac\omega2,\qquad
  \lambda_-=-\frac{s}{1-c}=-\cot\frac\omega2.
\]
Their magnitudes are reciprocal, so $\mu=\max\{\tan(\omega/2),\cot(\omega/2)\}\ge1$ and $\mu+\mu^{-1}=2/\sin\omega$. On the $\xi_\pm$ line, $\III=\lambda_\pm^2\,\I$ and $\Lambda=\tfrac12(1+\lambda_\pm^2)\,\I$, so $\Lambda(\xi_\pm,\xi_\pm)=\tfrac12(1+\lambda_\pm^2)\cdot2(1\pm c)=2$ and $\Lambda(\xi_+,\xi_-)=0$, so $\Lambda=\mathrm du^2+\mathrm dv^2$ \cite[pp.~529--530, (1.5)--(1.6)]{TKM}. As $\lambda_\pm^2\le\mu^2$, we get~\eqref{eq:shape}:
\[
  \frac{2}{1+\mu^2}\,\Lambda\le\I\le2\Lambda.
\]

Let $T$ be the derivative of a transition map at a point of a connected overlap. Both charts are oriented and make $\Lambda$ Euclidean, so $T\in SO(2)$. It preserves the null directions of $\II$, which are the coordinate axes, so $T$ is $\pm I_2$ or $\pm$ the rotation by $\pi/2$. The latter exchange the axes and reverse the sign of the mixed coefficient of $\II$, as $(u,v)\mapsto(v,-u)$ does in Appendix~\ref{app:chebyshev}. That coefficient is $\sin\omega>0$ in both charts, so $T=\pm I_2$, which is constant on the overlap by continuity. Integrating $T$ gives the transition statement. Klotz Milnor obtains it instead from the complex derivative of $u+iv$.
\end{proof}

\subsection{Signs of the turning terms for variable curvature}\label{app:variable}

We use the notation of Section~\ref{sec:variable} in a smooth asymptotic chart; $\ell_u=Ap$, $\ell_v=Bq$. The asymptotic Codazzi equations \cite[\S1.1, (1.14)--(1.15)]{RogersSchief2002}, with $(a,b)=(kA,kB)$, give the Christoffel symbols in $\nabla_vY_u=\Gamma^1_{uv}Y_u+\Gamma^2_{uv}Y_v$:
\begin{equation}\label{eq:vc-christoffel}
  \Gamma^1_{uv}=-\tfrac12\ell_v,\qquad \Gamma^2_{uv}=-\tfrac12\ell_u.
\end{equation}
We derive~\eqref{eq:vc-turning} from~\eqref{eq:vc-christoffel} in our orientation, without using the sign conventions of~\cite{Efimov1966}.

\begin{proof}[Derivation of \eqref{eq:vc-turning}]
Since the coordinate fields commute, \eqref{eq:vc-christoffel} gives
\[
  \nabla_uY_v=\nabla_vY_u=-\tfrac{AB}2\,(qX_1+pX_2).
\]
As $\nabla_uX_1=Ag_1X_1^\perp$ and ${}^\perp$ commutes with $\nabla$, differentiating $X_2=cX_1+sX_1^\perp$ along $u$ gives $\nabla_uX_2=(\omega_u+Ag_1)X_2^\perp$. Projecting $\nabla_u(BX_2)=\nabla_uY_v$ onto $X_2^\perp$, with $\langle X_1,X_2^\perp\rangle=-s$, gives
\[
  B(\omega_u+Ag_1)=\tfrac{AB}2\,sq,\qquad\text{so}\qquad Ag_1=-\omega_u+J.
\]
Similarly $\nabla_vX_2=Bg_2X_2^\perp$, and differentiating $X_1=cX_2-sX_2^\perp$ along $v$ gives $\nabla_vX_1=(Bg_2-\omega_v)X_1^\perp$. Projecting $\nabla_v(AX_1)=\nabla_vY_u$ onto $X_1^\perp$, with $\langle X_2,X_1^\perp\rangle=s$, gives
\[
  A(Bg_2-\omega_v)=-\tfrac{AB}2\,sp,\qquad\text{so}\qquad Bg_2=\omega_v-H.
\]
\end{proof}

\subsection{Characteristic square in a smooth normal disk}\label{app:vc-square}

\begin{proof}[Proof of Lemma~\ref{lem:vc-square}]
For the fixed disk, write \(L=L(R)\). The construction starts with two unit asymptotic flows. Their
composition already gives one characteristic family; a change of
the second flow time makes the other family characteristic as well.

\emph{Control of the commutator.}
The disk is contractible, so the principal lines admit smooth unit
sections. If the principal curvatures are \(\lambda_1,-\lambda_2\), the two
null lines have components \((\sqrt{\lambda_2},\pm\sqrt{\lambda_1})\) in this
frame. Normalize and orient them to obtain global asymptotic fields
\(X,V\), and set \(z=\langle X,V\rangle\).
The mixed Christoffel coefficients from the asymptotic Codazzi
equations (Appendix~\ref{app:variable}), together with unit length,
give
\begin{align*}
 \nabla_V X&=\tfrac12 X(\ell)(zX-V), &
 \nabla_X V&=\tfrac12 V(\ell)(-X+zV),\\
 [X,V]&=a_1X+a_2V, &
 (a_1,a_2)&=\tfrac12\bigl(-V(\ell)-zX(\ell),\ X(\ell)+zV(\ell)\bigr).
\end{align*}
In particular \(|a_1|,|a_2|\le L\).

\emph{Composing the flows.}
Write \(\Phi_X^u\) and \(\Phi_V^t\) for the flows of \(X\) and \(V\).
Set \(F(u,t)=\Phi_V^t(\Phi_X^u(o))\), where \(o\) is the center. The flows exist for \(|u|+|t|<R\): the radial distance
increases by at most the length traveled, so each segment with
time strictly within this budget stays in a compact smaller disk.
Write \(F_u=aX+bV\). Since \(F_t=V\), torsion freeness gives
\begin{align*}
 0&=\nabla_t F_u-\nabla_u F_t
    =a_tX+b_tV-a[X,V],\\
 a_t&=aa_1,\qquad b_t=aa_2,\qquad a(u,0)=1,\quad b(u,0)=0.
\end{align*}
Integrating first for \(a\), then for \(b\), gives
\begin{equation}\label{eq:vc-flow-bounds}
 e^{-L|t|}\le a\le e^{L|t|},\qquad
 |b|\le e^{L|t|}-1,\qquad |b_t|\le Le^{L|t|}.
\end{equation}

\emph{Changing the flow time.}
For \(G(u,v)=F(u,t(u,v))\), the unwanted component of \(G_u\)
is \((b+t_u)V\). Cancel it by solving \(t_u=-b(u,t)\) with
\(t(0,v)=v\). For fixed \(u\), varying \(v\) keeps \(G(u,v)\) on the
same \(V\)-flow line. For \(|u|,|v|<5r/4\) and provisionally \(|t|\le2r\),
we have \(L|t|\le\tfrac14\), so \eqref{eq:vc-flow-bounds} gives
\[
 |b|\le Le^{1/4}|t|,
 \qquad |t(u,v)|\le |v|e^{|u|Le^{1/4}}
       \le (5r/4)e^{1/4}<2r
\]
by Gronwall, using \(\tfrac5{32}e^{1/4}<\tfrac14\). The region
\(|u|\le5r/4,\ |t|\le2r\) lies strictly inside the flow domain.
The strict bound on \(t\) therefore lets the time change continue
in both \(u\) directions throughout the neighborhood.

Now
\[
 G_u=aX,\qquad
 G_v=t_vV,\qquad
 t_v(u,v)=\exp\!\left(-\int_0^u b_t(\xi,t(\xi,v))\,\dd\xi\right)>0.
\]
The last identity follows by differentiating the time-change equation
in \(v\), with \(t_v(0,v)=1\). Transversality gives a local
diffeomorphism. On the closed square the bounds~\eqref{eq:vc-flow-bounds} on \(a,b_t\) give
\(|\log a|\le\tfrac14\) and \(|\log t_v|\le\tfrac18e^{1/4}\), hence the
claimed speed bounds. When \(L=0\), the same equations give \(a=t_v=1\).
\end{proof}

\bibliographystyle{amsplain}
\bibliography{QHT_Smooth_Journal}

\end{document}